\documentclass[11pt,oneside]{amsart}
\usepackage{lmodern}
\usepackage[T1]{fontenc}
\usepackage[utf8]{inputenc}
\usepackage{color}
\usepackage{amstext}
\usepackage{amsthm}
\usepackage{amssymb}
\usepackage[letterpaper]{geometry}
\usepackage{microtype}
\usepackage[unicode=true,
 bookmarks=true,bookmarksnumbered=true,bookmarksopen=false,
 breaklinks=false,pdfborder={0 0 0},pdfborderstyle={},backref=false,colorlinks=true]
 {hyperref}
\hypersetup{pdftitle={Entropy for free group actions and rigidity of Connes-Størmer shifts},
 pdfsubject={Free groups, entropy and operator algebras},
 allcolors=deep}

\makeatletter
\numberwithin{equation}{section}
\numberwithin{figure}{section}
\theoremstyle{plain}
\newtheorem{thm}{\protect\theoremname}[section]
\theoremstyle{plain}
\newtheorem{cor}[thm]{\protect\corollaryname}
\theoremstyle{plain}
\newtheorem{lem}[thm]{\protect\lemmaname}
\theoremstyle{plain}
\newtheorem{prop}[thm]{\protect\propositionname}
\theoremstyle{definition}
\newtheorem{defn}[thm]{\protect\definitionname}

\@ifundefined{date}{}{\date{}}
\usepackage{fullpage}
\usepackage{microtype}
\usepackage{xcolor}
\definecolor{deep}{RGB}{21,81,104}
\makeatother

\providecommand{\corollaryname}{Corollary}
\providecommand{\definitionname}{Definition}
\providecommand{\lemmaname}{Lemma}
\providecommand{\propositionname}{Proposition}
\providecommand{\theoremname}{Theorem}

\begin{document}
\title{Entropy for free group actions\\
and rigidity of Connes--Størmer shifts}
\date{\today}
\author{Dima Shlyakhtenko}
\begin{abstract}
We construct an analogue of Bowen’s $f$-invariant for state-preserving
actions of finitely generated free groups on von Neumann algebras.
For Bernoulli shifts with a faithful state on a finite-dimensional
base algebra, this invariant recovers the entropy of the base state.
A related invariant shows that the base entropy is also a conjugacy
invariant for Connes--Størmer Bernoulli shifts of finitely generated
free groups. For every countable nonamenable group, we show that conjugacy
of Connes--Størmer Bernoulli shifts determines the multiplicative
subgroup of $\mathbb{R}_{>0}$ generated by the ratios of the eigenvalues
of the density matrix of the base state.
\end{abstract}

\maketitle

\section{Introduction}

In their fundamental paper \cite{CS}, Connes and Størmer introduced
a notion of dynamical entropy for automorphisms of finite von Neumann
algebras. They used it to distinguish a class of shift actions of
$\mathbb{Z}$ on the hyperfinite $\mathrm{II}_{1}$ factor. We recall
their construction.

Let $G$ be a countably infinite discrete group and let $d\geq2$
be an integer. Fix a positive invertible matrix $D\in M_{d}(\mathbb{C})$
with $\operatorname{Tr}D=1$. We call the faithful state $\varphi_{D}(x)=\operatorname{Tr}(Dx)$
on $M_{d}(\mathbb{C})$ the base state. Consider
\[
(\mathcal{M}_{D},\psi_{D})=\overline{\bigotimes}_{g\in G}(M_{d}(\mathbb{C}),\varphi_{D}),\qquad R_{D}=(\mathcal{M}_{D})^{\psi_{D}}.
\]
Let $\alpha^{D}$ be the left Bernoulli shift action of $G$. Thus
$\alpha_{g}^{D}$ takes the $h$-th tensor copy of $M_{d}(\mathbb{C})$
to the $gh$-th tensor copy (we call these tensor copies sites). Here
$R_{D}$ is the centralizer of $\psi_{D}$. It is the hyperfinite
$\mathrm{II}_{1}$ factor. The restriction of $\psi_{D}$ to $R_{D}$
is the normalized trace $\tau_{D}$ on $R_{D}$. 

Since $\alpha^{D}$ preserves $\psi_{D}$, it leaves $R_{D}$ invariant.
We call $\alpha^{D}$ on $\mathcal{M}_{D}$ the full tensor product
action. Following Popa \cite[Section 2.2.4]{Popa} (see also \cite{PP}),
we call the restriction $\sigma^{D}=\alpha^{D}|_{R_{D}}$ the Connes--Størmer
Bernoulli shift. If $D$ is a multiple of the identity, then $\psi_{D}$
is a trace, so that $R_{D}=\mathcal{M}_{D}$ and $\alpha^{D}=\sigma^{D}$.

Let $d_{1},\ldots,d_{d}$ be the eigenvalues of $D$, counted with
multiplicity. The entropy of the base state is
\[
H_{D}=-\sum_{i=1}^{d}d_{i}\log d_{i}.
\]

For $G=\mathbb{Z}$, Connes and Størmer \cite[Theorem 4]{CS} proved
that the entropy of $\sigma_{1}^{D}$ is precisely $H_{D}$. In a
recent breakthrough, Nicoara and Popa \cite[Theorem 1.1]{NP} proved
that two such shifts are conjugate if and only if their base entropies
agree.

Kawahigashi \cite[Proposition 15]{Kaw} extended Connes--Størmer
entropy to actions of amenable groups and showed that the entropy
$H_{D}$ of the base state is again a conjugacy invariant for Connes--Størmer
Bernoulli shifts.

For free groups, Bowen’s $f$-invariant \cite{Bowen} plays the role
of Kolmogorov--Sinai entropy for measure-preserving actions on probability
spaces. Since the Connes--Størmer entropy is a noncommutative analogue
of Kolmogorov--Sinai entropy, it is natural to ask whether there
is a noncommutative version of the $f$-invariant for free groups.

We introduce two noncommutative analogues, $f_{\mathrm{lr}}$ and
$f_{\mathrm{ab}}$, which recover the entropy of the base state $\varphi_{D}$
from the full tensor product action and the Connes--Størmer Bernoulli
shift, respectively. We define $f_{\mathrm{lr}}$ for actions admitting
a generating channel, subject to the finiteness conditions in Section~\ref{sec:invariant}.
The invariant $f_{\mathrm{ab}}$ is defined directly in terms of invariant
maximal abelian subalgebras. The result for the full tensor product
action answers the entropy invariance question of Vaes and Verraedt
\cite[Introduction]{VV} for finitely generated free groups and finite-dimensional
matrix bases.

Let $E\in M_{b}(\mathbb{C})$, $b\geq2$, be positive and invertible
with $\operatorname{Tr}E=1$, and use the same notation for $E$.
By a conjugacy we mean a normal $*$-isomorphism intertwining the
two actions and preserving the specified states. For the full tensor
product actions these are the product states, and for the Connes--Størmer
shifts they are the normalized traces.
\begin{thm}
\label{th:main} Suppose $G=\mathbb{F}_{r}$ with $1\le r<\infty$.
Then
\[
f_{\mathrm{lr}}(\alpha^{D},\psi_{D})=f_{\mathrm{ab}}(\sigma^{D})=H_{D}.
\]
In particular, if $\sigma^{D}$ and $\sigma^{E}$ are conjugate, or
if $\alpha^{D}$ and $\alpha^{E}$ are conjugate, then $H_{D}=H_{E}$.
\end{thm}

Consider now the \emph{ratio group} of $D$,
\[
\Lambda_{D}=\langle d_{i}/d_{j}:1\le i,j\le d\rangle\subset\mathbb{R}_{>0}.
\]
Note that the point spectrum of the modular operator of $\psi_{D}$
satisfies $\operatorname{Sp}_{\mathrm{p}}(\Delta_{\psi_{D}})=\Lambda_{D}$.

In sharp contrast to the case $G=\mathbb{Z}$ \cite{NP}, Popa \cite[Theorem 5.5 and Corollary 5.6]{Popa}
proved that $\Lambda_{D}$ is an outer conjugacy invariant of $\sigma^{D}$
whenever $G$ contains an infinite normal subgroup $H$ such that
$(G,H)$ has relative property $(T)$ (see \cite{PopaStrong,PopaGap,VV}
for related work and extensions to other classes of nonamenable groups). 

For ordinary conjugacy, our second theorem extends Popa’s conclusion
about the ratio group to every countable nonamenable group.

Moreover, any such conjugacy extends to an isomorphism intertwining
the full tensor product actions up to a twist by characters of the
ratio group, in the following sense. Give $\Lambda_{D}$ the discrete
topology. For a character $\chi\in\widehat{\Lambda_{D}}$ define the
one-site automorphism $\gamma_{\chi}^{D}$ and its product $\beta_{\chi}^{D}$
by
\[
\gamma_{\chi}^{D}(e_{ij})=\chi(d_{i}/d_{j})e_{ij},\qquad\beta_{\chi}^{D}=\bigotimes_{h\in G}\gamma_{\chi}^{D},
\]
where the matrix units refer to an eigenbasis of $D$. The product
action fixes $R_{D}$ pointwise.
\begin{thm}
\label{th:general} Let $G$ be countable and nonamenable. Let $\theta:R_{D}\to R_{E}$
be a conjugacy between $\sigma^{D}$ and $\sigma^{E}$. Then $\Lambda_{D}=\Lambda_{E}$.
Moreover, there exists a homomorphism $G\ni g\mapsto\chi_{g}\in\widehat{\Lambda_{E}}$
so that $\theta$ extends to a state-preserving normal isomorphism
$T:\mathcal{M}_{D}\to\mathcal{M}_{E}$ satisfying
\[
\alpha_{g}^{E}\circ T=\beta_{\chi_{g}}^{E}\circ T\circ\alpha_{g}^{D},\qquad g\in G.
\]
In particular, the full tensor product actions $\alpha^{D}$ and $\alpha^{E}$
are state-preservingly conjugate by $(\bigotimes_{h\in G}\gamma_{\chi_{h}}^{E})\circ T$. 
\end{thm}

Note that the last conjugacy may restrict to a different map on $R_{D}$. 

Since a state-preserving isomorphism intertwines the modular groups,
we obtain, for countable nonamenable $G$, 
\[
(R_{D},\sigma^{D})\simeq(R_{E},\sigma^{E})\quad\Longleftrightarrow\quad(\mathcal{M}_{D},\psi_{D},\alpha^{D})\simeq(\mathcal{M}_{E},\psi_{E},\alpha^{E}).
\]

\begin{cor}
\label{cor:binary} Let $G$ be countable and nonamenable and let
$D,E\in M_{2}(\mathbb{C})$ be invertible densities. The Connes--Størmer
shifts $\sigma^{D}$ and $\sigma^{E}$ are conjugate if and only if
$\Lambda_{D}=\Lambda_{E}$.
\end{cor}

\begin{proof}
Necessity follows from Theorem~\ref{th:general}. A trivial ratio
group gives the tracial state. Otherwise the common ratio group is
infinite cyclic with a unique generator $\rho>1$. Both densities
have eigenvalues $1/(1+\rho)$ and $\rho/(1+\rho)$. In either case
conjugating by the same unitary at every site identifies the two shifts.
\end{proof}
For matrix bases of arbitrary size, our results leave open whether
equality of the base entropies and of the ratio groups suffices for
conjugacy of the Connes--Størmer shifts of a nonabelian free group
of finite rank.

\subsection{Outline of the proofs}

We begin with a general discussion of $f$-like invariants associated
to functions defined on finite subsets of a free group $G=\mathbb{F}_{r}$,
$1\leq r<\infty$. We then define a conjugacy invariant $f_{\mathrm{lr}}$
for state-preserving free group actions, extending Bowen's $f$-invariant
\cite{Bowen}. Given two generating channels for an action on a von
Neumann algebra $M$, we pair them using the left and right actions
of $M$ on its standard Hilbert space. Each channel is indexed by
a copy of the group. Proposition~\ref{prop:exchange} allows us to
exhaust the two copies of $G$ in either order. The resulting identity
gives independence of the generating channel.

For the full tensor product action we obtain $f_{\mathrm{lr}}(\alpha^{D},\psi_{D})=H_{D}$.
On passing to the centralizer, however, $f_{\mathrm{lr}}(\sigma^{D},\tau_{D})=+\infty$
whenever $r\geq2$ and $D$ is nonscalar (Corollary~\ref{cor:centralizer}).

The proofs of our main results for Connes--Størmer Bernoulli shifts
rely on an inequality for conditional entropy on the tree (Theorem~\ref{th:cond}).
Let $(W_{g})_{g\in G}$ be pairwise commuting matrix factors acting
on a Hilbert space with a fixed unit vector. Put $W_{U}=\bigvee_{g\in U}W_{g}$
and $W=W_{G}$. Suppose that two algebras $P,Q$ satisfy $P=(Q\vee W)'$
and $Q=(P\vee W)'$. We show that if the functions $U\mapsto h_{P}(U)=H(W_{U}\mid P)$
and $U\mapsto h_{Q}(U)=H(W_{U}\mid Q)$ are invariant under left translation,
then
\begin{equation}
f(h_{P})+f(h_{Q})\geq0.\tag{*}\label{eq:tree-intro}
\end{equation}

For an invariant maximal abelian subalgebra of $R_{D}$ we can take
$P=Q$ to be its right action in the standard representation of $\mathcal{M}_{D}$.
The resulting positivity of a single conditional term gives a variational
formula inside $R_{D}$, 
\[
H_{D}=\sup_{C}f(\sigma^{D}|_{C}),
\]
where $C$ runs over invariant maximal abelian subalgebras with a
finite generating partition. Here $f$ is the classical invariant
for the restricted trace. The supremum is invariant under conjugacy,
and we call it $f_{\operatorname{ab}}$. This gives Theorem~\ref{th:main}.

In Section~\ref{sec:coupling} we prove Theorem~\ref{th:general}
for nonabelian free groups of finite rank. We apply the inequality~\eqref{eq:tree-intro}
to a coupling constructed from the conjugacy $\theta$. Let $\Omega$
be the distinguished vector of this coupling. Write $X_{U}$ and $Y_{U}$
for the algebras of the sites in $U$ on the $D$- and $E$-sides
of the coupling, respectively. We take $W_{U}=X_{U}\vee Y_{U}$, $P=Z(W)$
and $Q=W'$. In applying Proposition~\ref{prop:exchange}, we first
exhaust the sites corresponding to $D$ for $h_{P}$ and those corresponding
to $E$ for $h_{Q}$. This gives
\[
\begin{aligned}0\leq f(h_{P})+f(h_{Q}) & \leq\big(H_{D}-H_{E}+f(d_{Y})\big)+\big(H_{E}-H_{D}+f(d_{X})\big)\\
 & =f(d_{X}+d_{Y}),
\end{aligned}
\]
where $d_{X}$ and $d_{Y}$ are the nonnegative error terms defined
in \eqref{eq:dx} and \eqref{eq:dy}. Thus the base entropies cancel.
The sum $d_{X}+d_{Y}$ grows at most logarithmically in the number
of sites. For $r\geq2$, Corollary~\ref{cor:vanishing} therefore
shows that for every finite $U\subset G$ the error terms vanish:
\[
\begin{aligned}d_{X}(U) & =|U|H_{D}+H(X_{U}\mid Q\vee Y_{G})=0,\\
d_{Y}(U) & =|U|H_{E}+H(Y_{U}\mid P\vee X_{G})=0.
\end{aligned}
\]
When $r=1$, however, the logarithmic bound alone implies that $f(d_{X}+d_{Y})=0$
by Lemma~\ref{lem:strict}. Thus the inequality $f(d_{X}+d_{Y})\geq0$
places no further restriction on the error terms (see Section~\ref{subsec:ratios}).

The vanishing of the error terms implies, by the equality case of
entropy duality, that $\Omega$ is cyclic for $Q\vee Y_{G}$. From
this we recover the ratio group and construct the partial isometries
needed to extend $\theta$ to an isomorphism $\mathcal{M}_{D}\to\mathcal{M}_{E}$.
In Section~\ref{sec:general} we use the theorem of Gaboriau and
Lyons to replace the inclusion of a free subgroup by a random embedding
of $\mathbb{F}_{2}$ into $G$. We apply the averaged entropy inequality
of Lemma~\ref{lem:averaged} to the resulting random blocks of sites.
If the ratio groups differed, we could use the coupling to construct
almost invariant probability measures on $\mathbb{F}_{2}$, contradicting
nonamenability.

In Appendix~\ref{sec:st} we return to $G=\mathbb{F}_{r}$, $1\le r<\infty$,
and relate the invariants of Sections~\ref{sec:invariant} and~\ref{sec:masa}
to the Sauvageot--Thouvenot theory of stationary couplings. Let $\lambda$
be a stationary coupling of $R_{D}$ with an ergodic finite-alphabet
process $X$, and let $\mathcal{H}_{\lambda}$ be the joint GNS space.
Suppose that $\dim_{R_{D}}\mathcal{H}_{\lambda}<\infty$ and that
the algebra generated by the coordinates of $X$ is maximal abelian
in the commutant of $R_{D}$ on $\mathcal{H}_{\lambda}$. Then Theorem~\ref{th:stcs}
gives the sharp bound
\[
f(X)+(r-1)\log\dim_{R_{D}}\mathcal{H}_{\lambda}\le H_{D}.
\]
Appendix~\ref{app:domain} gives two examples illustrating the domain
of $I_{\phi}$.

\subsection*{AI use}

The author used OpenAI’s ChatGPT in developing the results of this
paper and in preparing the manuscript. The idea of extending Bowen’s
$f$-invariant to the noncommutative setting is due to the author.
The key idea of using the coupling of the left and right actions in
the definition of the invariant was suggested by ChatGPT.

\subsection*{Acknowledgements}

This research was sponsored in part by the Army Research Office and
was accomplished under Grant Number W911NF-25-1-0075. The views and
conclusions contained in this document are those of the authors and
should not be interpreted as representing the official policies, either
expressed or implied, of the Army Research Office or the U.S. Government.
The U.S. Government is authorized to reproduce and distribute reprints
for Government purposes notwithstanding any copyright notation herein.
Research was also supported in part by NSF grant DMS-2348633.

\section{Preliminaries: entropy calculations on a free group}\label{sec:tree}

In this section and the next, let $G=\mathbb{F}_{r}$, $1\le r<\infty$,
with free generating set $S=\{s_{1},\dots,s_{r}\}$. We denote by
$B_{n}$ the $n$-ball about the neutral element $e$. We call a finite
set connected if it is connected in the Cayley tree with edges $\{x,sx\}$,
$s\in S$. 

Bowen’s construction \cite{Bowen} starts with a probability-preserving
action of $G$ and a finite measurable partition $\mathcal{P}$. To
each finite set $U\subset G$ he associates the Shannon entropy
\[
h_{\mathcal{P}}(U)=H\left(\bigvee_{g\in U}g\mathcal{P}\right).
\]
This function is invariant under left translation and submodular (see
below for a definition). We formulate Bowen’s $f$-invariant for functions
with these two properties, first on finite subsets of $G$ and then
on finite subsets of the disjoint union of two copies of $G$. In
contrast to the classical case, functions arising from quantum conditional
entropy need not be increasing and may take negative values. We therefore
impose neither monotonicity nor nonnegativity.

\subsection{Invariant submodular functions}

Let $\mathcal{C}_{S}$ denote the family of finite connected sets
containing $e$. For finite $U\subset G$, write $U_{s}=U\cup sU$.
Counting edges in $U\in\mathcal{C}_{S}$ gives 
\begin{equation}
\sum_{s\in S}|U\cap sU|=|U|-1,\qquad(1-2r)|U|+\sum_{s\in S}|U_{s}|=1.\label{eq:card}
\end{equation}

Indeed, $U\cap sU$ consists of the terminal vertices of the edges
$x\mapsto sx$ with both endpoints in $U$. Each internal edge is
counted once as $s$ ranges over $S$, and the subtree on $U$ has
$|U|-1$ edges.

A real-valued function $a$ on finite subsets of $G$ is \textit{submodular}
if 
\[
a(U\cup\{x\})-a(U)\ge a(V\cup\{x\})-a(V)\qquad(U\subset V,\ x\notin V).
\]
Throughout, all set functions are assumed to vanish on the empty set.
We call $a$ \emph{invariant} if $a(gU)=a(U)$ for every $g\in G$
and every finite $U\subset G$. Following Bowen \cite{Bowen}, put
\[
F_{S}(a,U)=(1-2r)a(U)+\sum_{s\in S}a(U_{s}),\qquad f_{S}(a)=\inf_{U\in\mathcal{C}_{S}}F_{S}(a,U).
\]
For a function $L(\cdot,\cdot)$ on two disjoint copies of $G$, invariance
refers to simultaneous translation. Submodularity refers to subsets
of the disjoint union. Put 
\[
F_{S}(L,U,V)=(1-2r)L(U,V)+\sum_{s\in S}L(U_{s},V_{s}).
\]

For $a=h_{\mathcal{P}}$, the assertions of the next lemma follow
from Bowen’s results on monotonicity under splittings and independence
of the free generating set \cite[Proposition 5.1]{Bowen}, \cite[Theorem 1.5]{BowenF}.
See also Seward \cite[Lemma 3.1 and Theorem 3.2]{SewSub}. Our proof
uses only submodularity and invariance. We do not assume that the
set function is increasing, since quantum conditional entropy can
be negative.
\begin{lem}
\label{lem:tree} For invariant submodular functions $a,L$, the expressions
$F_{S}(a,U)$ and $F_{S}(L,U,V)$ are nonincreasing when a nonempty
connected argument is enlarged to a connected set. In particular 
\[
f_{S}(a)=\lim_{n\to\infty}F_{S}(a,B_{n})\le a(\{e\}),
\]
and $f_{S}(a)$ is independent of the free generating set $S$. 
\end{lem}

\begin{proof}
Let $x$ lie outside and be adjacent to a nonempty connected set $U$.
For each $s\in S$, invariance gives
\[
\delta=L(U\cup\{x\},V)-L(U,V)=L(sU\cup\{sx\},sV)-L(sU,sV).
\]
Each point added to $U_{s}$ when we adjoin $x$ to $U$ is either
$x$ or $sx$. Since $(U_{s},V_{s})$ contains both comparison sets,
submodularity bounds each increment by $\delta$, even when the points
are added successively. Since $x$ has precisely one neighbor in $U$,
the number of additions is 
\[
\sum_{s\in S}\big(2-\mathbf{1}_{U}(s^{-1}x)-\mathbf{1}_{U}(sx)\big)=2r-1.
\]
Thus the total change is at most $(1-2r)\delta+(2r-1)\delta=0$, even
for negative $\delta$. The same argument applies to $V$. Word balls
are cofinal, and subadditivity gives the bound at $B_{0}=\{e\}$.

Permuting the generators or inverting one of them leaves $F_{S}(a,U)$
unchanged. For the remaining Nielsen move replace $u$ by $uv$, where
$u,v\in S$ are distinct. Let $S'$ be the new free generating set.
Given $U\in\mathcal{C}_{S}$, put $V=U\cup v^{-1}U$. The set $V$
is connected for $S'$ since one can replace the old edge $x\to ux$
by $x\to v^{-1}x\to ux$. Put 
\[
m=|V|-|U|,\qquad\delta=a(V)-a(U)=a(U_{v})-a(U).
\]

Then
\begin{align*}
V\cup uvV & =U_{u}\cup v^{-1}U\cup uvU,\\
V\cup vV & =U_{v}\cup v^{-1}U,\\
V\cup sV & =U_{s}\cup v^{-1}U\cup sv^{-1}U\qquad(s\ne u,v).
\end{align*}
There are $2+1+2(r-2)=2r-1$ sets to adjoin on the right. When adjoining
$v^{-1}U$, $uvU$ or $sv^{-1}U$, the set already present contains
$U$, $uU$ or $sU$, respectively. In each case the set to be adjoined
has exactly $m$ points outside this translate of $U$. On the other
hand, \eqref{eq:card} gives
\[
\sum_{t\in S^{\prime}}|V\cup tV|-\sum_{s\in S}|U\cup sU|=(2r-1)m.
\]
Thus every addition contributes exactly $m$ new points. If $C$ is
the set already present, $T$ the set being adjoined and $U_{0}$
the corresponding translate of $U$, then $T\setminus U_{0}=T\setminus C$.
By submodularity and invariance,
\[
a(C\cup T)-a(C)\le a(U_{0}\cup T)-a(U_{0})=\delta.
\]
Summing these inequalities gives $F_{S'}(a,V)\le F_{S}(a,U)$. Taking
infima gives $f_{S'}(a)\le f_{S}(a)$. Apply the same argument to
the inverse move, first inverting $v$.
\end{proof}
We write $f(a)\in[-\infty,\infty)$ for $f_{S}(a)$ and $F_{n}(a)=F_{S}(a,B_{n})$.
For the two copies of $G$, let $m,n\geq0$ be the respective integer
radii and write $F_{m,n}(L)=F_{S}(L,B_{m},B_{n})$. Note that $f(U\mapsto|U|)=1$.

\subsection{Functions on two copies of $G$}

The next proposition allows us to exhaust the two copies of $G$ in
either order. For example, let $\mathcal{P},\mathcal{Q}$ be finite
measurable partitions of a probability space on which $G$ acts by
measure-preserving transformations. Write $\mathcal{P}^{U}=\bigvee_{g\in U}g\mathcal{P}$
and similarly for $\mathcal{Q}$. For
\[
L(U,V)=H(\mathcal{P}^{U}\vee\mathcal{Q}^{V}),
\]
the two decompositions of the joint $f$-invariant in \eqref{eq:exchange}
are precisely Bowen’s Abramov--Rohlin formula for the two ordered
pairs $(\mathcal{P},\mathcal{Q})$ and $(\mathcal{Q},\mathcal{P})$
\cite[Theorem 1.3]{BowenAR}, \cite[Section 2]{BG}. See also the
use of two radii in Shriver \cite[proof of Corollary 3.5]{Shriver}.
In general, $F_{m,n}(L)$ is nonincreasing in each radius even when
$L$ itself is not monotone.
\begin{prop}
\label{prop:exchange} Let $L$ be invariant and submodular. Suppose
that the decreasing limits 
\[
c(U)=\lim_{V\uparrow G}\big(L(U,V)-L(\varnothing,V)\big),\qquad d(V)=\lim_{U\uparrow G}\big(L(U,V)-L(U,\varnothing)\big)
\]
are finite for all finite $U,V\subset G$. Then $c,d$ are invariant
and submodular, and 
\begin{equation}
f(L(\cdot,\varnothing))+f(d)=\inf_{m,n\geq0}F_{m,n}(L)=f\big(U\mapsto L(U,U)\big)=f(L(\varnothing,\cdot))+f(c).\label{eq:exchange}
\end{equation}
\end{prop}

\begin{proof}
Invariance and submodularity pass to the limits by using a common
conditioning set in each inequality. The diagonal function $U\mapsto L(U,U)$
is invariant and submodular, and $F_{n,n}(L)=F_{n}(U\mapsto L(U,U))$.
By Lemma~\ref{lem:tree}, $F_{m,n}(L)$ is nonincreasing in each
radius, so
\[
\inf_{m,n\geq0}F_{m,n}(L)=\lim_{n\to\infty}F_{n,n}(L)=f\big(U\mapsto L(U,U)\big).
\]

Now fix $n$ and let $m\to\infty$. In the difference $F_{m,n}(L)-F_{m}(L(\cdot,\varnothing))$
the term $L(B_{m},B_{n})-L(B_{m},\varnothing)$ tends to $d(B_{n})$.
For each $s\in S$, we likewise have
\[
L(B_{m}\cup sB_{m},B_{n}\cup sB_{n})-L(B_{m}\cup sB_{m},\varnothing)\longrightarrow d(B_{n}\cup sB_{n}),
\]
since $B_{m}\cup sB_{m}$ exhausts $G$. Thus $F_{m,n}(L)-F_{m}(L(\cdot,\varnothing))\to F_{n}(d)$.
This limit is finite, so
\[
\inf_{m\geq0}F_{m,n}(L)=f(L(\cdot,\varnothing))+F_{n}(d)
\]
even when $f(L(\cdot,\varnothing))=-\infty$. Taking the infimum over
$n$ proves the first equality in \eqref{eq:exchange}. Interchanging
the two copies gives the last equality.
\end{proof}

\subsection{Sublinear error terms}

The following estimate on word balls is a submodular version of Seward’s
calculation for relative Shannon entropy \cite[Lemmas 3.1 and 3.2]{SewFinite}.
For a related argument using log determinants, see Austin \cite[Lemma 12.5 and (12.13)]{Austin}.
We use this estimate in Section~\ref{sec:centralizer} and its corollary
in Sections~\ref{sec:coupling} and~\ref{sec:general}.
\begin{lem}
\label{lem:strict} Let $a$ be invariant and submodular. Put $a_{n}=a(B_{n})$
and $\kappa=2r-1$. Then
\[
F_{n+1}(a)\le D_{n}:=\frac{a_{n+1}-\kappa a_{n}}{2}\le F_{n}(a).
\]
Suppose $a_{n}=o(|B_{n}|)$. If $r=1$ then $f(a)=0$. If $r>1$,
the limit of $a_{n}$ exists in $\mathbb{R}\cup\{+\infty\}$ and
\[
f(a)=(1-r)\lim_{n\to\infty}a_{n}.
\]
\end{lem}

\begin{proof}
As $t$ ranges over $S\cup S^{-1}$, the sets $tB_{n}\setminus B_{n}$
partition the sphere of radius $n+1$. By submodularity and invariance,
\[
a_{n+1}-a_{n}\le\sum_{t\in S\cup S^{-1}}\big(a(B_{n}\cup tB_{n})-a_{n}\big)=2\sum_{s\in S}\big(a(B_{n}\cup sB_{n})-a_{n}\big).
\]
This is the upper bound for $D_{n}$. For the other bound use the
tree identity
\[
B_{n+1}\cap sB_{n+1}=B_{n}\cup sB_{n}.
\]
Submodularity for $B_{n+1}$ and $sB_{n+1}$ gives
\[
a(B_{n+1}\cup sB_{n+1})+a(B_{n}\cup sB_{n})\le2a_{n+1}.
\]
Summing over $s\in S$ gives $F_{n+1}(a)+F_{n}(a)\le2D_{n}$, as required.

Thus $D_{n}\downarrow f(a)$. For $r=1$, its Cesàro means tend to
zero by sublinear growth. For $r>1$ we have $a_{n}=o(\kappa^{n})$.
Telescoping yields
\[
a_{n}=-2\sum_{j=0}^{\infty}\kappa^{-j-1}D_{n+j}.
\]
Since $D_{n+j}\le D_{0}$, monotone convergence gives $\lim_{n}a_{n}=-2f(a)/(\kappa-1)$,
including the case $f(a)=-\infty$.
\end{proof}
\begin{cor}
\label{cor:vanishing} Suppose that $r>1$ and let $a$ be a nonnegative
invariant submodular function on finite subsets of $G$. If $a(B_{n})=o(|B_{n}|)$
and $f(a)\geq0$, then $a$ vanishes identically.
\end{cor}

\begin{proof}
Let $\kappa=2r-1$. By Lemma~\ref{lem:strict}, $a(B_{n+1})\geq\kappa a(B_{n})$
for every $n$. Thus $0\leq\kappa^{n}a(\{e\})\leq a(B_{n})=o(\kappa^{n})$.
Invariance and subadditivity give $0\leq a(U)\leq|U|a(\{e\})=0$.
\end{proof}
For example, let $q$ be a nonnegative concave function on the nonnegative
integers with $q(0)=0$ and $q(k)=o(k)$. Then $a(U)=q(|U|)$ is submodular,
and Lemma~\ref{lem:strict} gives $f(a)=(1-r)\lim_{k\to\infty}q(k)$
for $r>1$.

\section{The invariant $f_{\mathrm{lr}}$}\label{sec:invariant}

Let $\alpha:G\curvearrowright(M,\phi)$ be an action by normal automorphisms
preserving a faithful normal state. 

\subsection{Generating channels}\label{subsec:channels}

Let $A$ be a finite-dimensional unital $C^{*}$-algebra. For finite
$U\subset G$, put 
\[
A_{U}=\bigotimes_{g\in U}A,\qquad A^{\otimes G}=\overline{\bigcup_{U}A_{U}}^{\,\|\cdot\|}.
\]
The inclusions adjoin identity factors. Write $s_{g}$ for the left
shift on this tensor product. Recall that a channel $\Phi:A^{\otimes G}\to M$
is a unital completely positive (u.c.p.) map. We write $\Phi_{U}=\Phi|_{A_{U}}$.
As in \cite[Section 3.1]{NS}, we view observations as channels with
finite-dimensional domain.
\begin{defn}
\label{def:channel} A \emph{generating channel} for the action $\alpha$
is a channel $\Phi:A^{\otimes G}\to M$ satisfying the following two
conditions.
\begin{itemize}
\item $\Phi$ is equivariant, i.e., $\Phi\circ s_{g}=\alpha_{g}\circ\Phi$
for all $g$.
\item For every finite-dimensional $C^{*}$-algebra $\mathfrak{C}$ and
every channel $u:\mathfrak{C}\to M$, there is a net of pairs $(U_{i},v_{i})$
with finite sets $U_{i}\subset G$ and channels $v_{i}:\mathfrak{C}\longrightarrow A_{U_{i}}$
such that
\[
(\Phi_{U_{i}}\circ v_{i})(c)\longrightarrow u(c)\quad\text{ultraweakly for every }c\in\mathfrak{C}.
\]
\end{itemize}
\end{defn}

Note that if $\alpha$ admits a generating channel $\Phi$, then $M$
is injective. Indeed, put $\mathcal{A}=A^{\otimes G}$ and let $\widehat{\Phi}:\mathcal{A}^{**}\to M$
be the normal extension of $\Phi$. We first show that $\widehat{\Phi}$
has a normal u.c.p. right inverse.

For $p\in M$ a projection, apply Definition~\ref{def:channel} to
\[
u_{p}:\mathbb{C}^{2}\to M,\qquad(z,w)\longmapsto zp+w(1-p).
\]
A weak-star cluster point $a$ of $v_{i}(1,0)$ in $\mathcal{A}^{**}$
is a positive contraction with $\widehat{\Phi}(a)=p$. Since 
\[
p=\widehat{\Phi}(a)^{2}\le\widehat{\Phi}(a^{2})\le p,
\]
$a$ belongs to the multiplicative domain. This domain is a von Neumann
algebra by separate normality of the multiplicative identities. Its
image under the normal homomorphism $\widehat{\Phi}$ contains every
projection of $M$. Thus the restriction to the multiplicative domain
is onto. If $z$ is the unit of its kernel and $j$ is the inverse
on the complementary summand, the required section is 
\[
\Theta(x)=j(x)+\phi(x)z,\qquad\widehat{\Phi}\circ\Theta=\mathrm{id}_{M}.
\]
Since $\mathcal{A}$ is an inductive limit of finite-dimensional algebras,
it is nuclear, so $\mathcal{A}^{**}$ is injective \cite{CE}. To
extend a u.c.p. map into $M$ from an operator subsystem, compose
it with $\Theta$, extend the resulting map into $\mathcal{A}^{**}$
and compose with $\widehat{\Phi}$.

\subsubsection{Examples}

We now construct generating channels for full tensor product actions
and for Connes--Størmer shifts. The construction from a finite generating
partition for an action on a classical measure space is given in Section~\ref{sec:probability}.

Let $\rho$ be a faithful state on $A$ and put
\[
(N,\psi)=\overline{\bigotimes}_{g\in G}(A,\rho).
\]
Write $\iota:A^{\otimes G}\to N$ for the inclusion and $E_{U}:N\to A_{U}$
for the $\psi$-preserving conditional expectation. If $P:N\to M\subset N$
is an equivariant normal conditional expectation, then $P\circ\iota$
is a generating channel for the restricted action on $M$. Indeed,
given a channel $u:\mathfrak{C}\to M$, put
\[
\Phi=P\circ\iota,\qquad v_{U}=E_{U}\circ u.
\]
Then for $c\in\mathfrak{C}$ we have 
\[
(\Phi_{U}\circ v_{U})(c)=(P\circ\iota\circ E_{U}\circ u)(c)\longrightarrow(P\circ u)(c)=u(c)\quad\text{ultraweakly}.
\]
Here we used the pointwise strong convergence of the product expectations
to the identity. Taking $P=\mathrm{id}_{N}$ gives the inclusion itself.
Taking $N=\mathcal{M}_{D}$ and $P$ to be the state-preserving conditional
expectation onto $R_{D}$ gives a generating channel for $\sigma^{D}$.

\subsection{The standard form pairing and the invariant $f_{\mathrm{lr}}$}

For a state $\rho$ on a finite-dimensional algebra let $H(\rho)=-\operatorname{Tr}(\rho\log\rho)$,
identifying $\rho$ with its density relative to the unnormalized
trace that assigns the value $1$ to every minimal projection. 

Given a state $\rho$ on the tensor product $\mathfrak{A}\otimes\mathfrak{B}$
of two finite-dimensional $C^{*}$-algebras, write $H_{\rho}(\mathfrak{A})=H(\rho|_{\mathfrak{A}})$
and put
\[
H_{\rho}(\mathfrak{A}\mid\mathfrak{B})=H_{\rho}(\mathfrak{A}\otimes\mathfrak{B})-H_{\rho}(\mathfrak{B}),\qquad I_{\rho}(\mathfrak{A}:\mathfrak{B})=H_{\rho}(\mathfrak{A})-H_{\rho}(\mathfrak{A}\mid\mathfrak{B}).
\]
We omit the subscript when the state is clear from the context. Recall
that
\[
-H(\mathfrak{A})\le H(\mathfrak{A}\mid\mathfrak{B})\le H(\mathfrak{A}).
\]

\emph{Strong subadditivity} \cite{LR} states that for a state on
$\mathfrak{A}\otimes\mathfrak{B}\otimes\mathfrak{C}$,
\[
H(\mathfrak{A}\mid\mathfrak{B}\otimes\mathfrak{C})\leq H(\mathfrak{A}\mid\mathfrak{B}).
\]
Let $\rho$ be any state on a tensor product of finite-dimensional
algebras and write $\mathfrak{A}_{U}=\bigotimes_{x\in U}\mathfrak{A}_{x}$.
Strong subadditivity implies that $U\mapsto H_{\rho}(\mathfrak{A}_{U})$
is submodular in the sense of Section~\ref{sec:tree}. For finite
$U\subseteq V$ and $x\notin V$,
\[
H(\mathfrak{A}_{U\cup\{x\}})-H(\mathfrak{A}_{U})=H(\mathfrak{A}_{x}\mid\mathfrak{A}_{U})\geq H(\mathfrak{A}_{x}\mid\mathfrak{A}_{V})=H(\mathfrak{A}_{V\cup\{x\}})-H(\mathfrak{A}_{V}).
\]

The \emph{data processing inequality} \cite{Lindblad} states that
if $\rho$ is a state on $\mathfrak{A}\otimes\mathfrak{B}$ and $u:\mathfrak{A}_{0}\to\mathfrak{A}$,
$v:\mathfrak{B}_{0}\to\mathfrak{B}$ are channels, then
\[
I_{\rho\circ(u\otimes v)}(\mathfrak{A}_{0}:\mathfrak{B}_{0})\leq I_{\rho}(\mathfrak{A}:\mathfrak{B}).
\]
When $u=\mathrm{id}_{\mathfrak{A}}$, the marginal on $\mathfrak{A}$
is unchanged, so this is equivalent to
\[
H_{\rho\circ(\mathrm{id}_{\mathfrak{A}}\otimes v)}(\mathfrak{A}\mid\mathfrak{B}_{0})\geq H_{\rho}(\mathfrak{A}\mid\mathfrak{B}).
\]

In the standard form of $M$ write $\xi_{\phi}$ for the state vector
and $J$ for modular conjugation. Given u.c.p. maps $u:\mathfrak{A}\to M$
and $v:\mathfrak{B}\to M$ from finite-dimensional algebras, define
a state on $\mathfrak{A}\otimes\mathfrak{B}^{\mathrm{op}}$ by 
\begin{equation}
\omega_{u,v}(x\otimes y^{\mathrm{op}})=\langle\xi_{\phi},u(x)Jv(y)^{*}J\xi_{\phi}\rangle.\label{eq:pair}
\end{equation}
The opposite map $v^{\mathrm{op}}:\mathfrak{B}^{\mathrm{op}}\to M^{\mathrm{op}}$
is again u.c.p. Composing it with the $*$-isomorphism $z^{\mathrm{op}}\mapsto Jz^{*}J$
from $M^{\mathrm{op}}$ onto $M'$ gives the map $y^{\mathrm{op}}\mapsto Jv(y)^{*}J$
in \eqref{eq:pair}. Its range commutes with that of $u$. Since both
domains are finite-dimensional, the product of the two maps is completely
positive. The marginals are $\phi\circ u$ and $(\phi\circ v)^{\mathrm{op}}$.
Using $J\xi_{\phi}=\xi_{\phi}$ gives 
\[
\omega_{u,v}(x\otimes y^{\mathrm{op}})=\omega_{v,u}(y\otimes x^{\mathrm{op}}).
\]
A similar construction with left and right multiplication was used
by Effros in his proof of joint convexity of relative entropy by matrix
convexity \cite[Section 2]{Effros}.

We now return to a generating channel $\Phi:A^{\otimes G}\to M$.
For a finite set $U\subset G$, recall that $\Phi_{U}$ is the restriction
of $\Phi$ to $A_{U}=\bigotimes_{x\in U}A_{x}$, where $A_{x}$ is
the copy of $A$ at $x$. We put
\[
h_{\Phi}(U)=H(\phi\circ\Phi_{U}),\qquad c_{\Phi}(U)=\inf_{\mathfrak{C},v}H_{\omega_{\Phi_{U},v}}(A_{U}\mid\mathfrak{C}^{\mathrm{op}}).
\]
Here the infimum is over all finite-dimensional algebras $\mathfrak{C}$
and channels $v:\mathfrak{C}\to M$, with $u=\Phi_{U}$ in \eqref{eq:pair}. 

For a second generating channel $\Psi:B^{\otimes G}\to M$ we use
the analogous notation $B_{V}$ and $\Psi_{V}$. 

The states $\omega_{\Phi_{U},\Psi_{V}}$ are compatible under restriction
and hence define a state on $A^{\otimes G}\otimes(B^{\otimes G})^{\mathrm{op}}$.
In Section~\ref{sec:coupling} we use the GNS representation of such
a joint state to realize the two families of sites as commuting algebras
on a common Hilbert space.
\begin{lem}
\label{lem:cond} Let $L(U,V)=H(\omega_{\Phi_{U},\Psi_{V}})$. Then
$L$ is invariant and submodular on the disjoint union of the two
copies of $G$, and
\[
c_{\Phi}(U)=\lim_{V\uparrow G}\big(L(U,V)-h_{\Psi}(V)\big),\qquad c_{\Psi}(V)=\lim_{U\uparrow G}\big(L(U,V)-h_{\Phi}(U)\big).
\]
The first limit formula requires only that $\Psi$ be generating,
and the second only that $\Phi$ be generating. In either formula
the channel on the side held fixed may be any channel from a finite-dimensional
algebra into $M$.
\end{lem}

\begin{proof}
The standard implementation of $\alpha$ fixes $\xi_{\phi}$ and commutes
with $J$. By equivariance of $\Phi$ and $\Psi$, the joint state
is therefore invariant under the simultaneous shift of the two copies
of $G$. Consequently, $L(gU,gV)=L(U,V)$ for every $g\in G$.

For a finite set of sites $E=U\sqcup V\subset G\sqcup G$, put $C_{E}=A_{U}\otimes B_{V}^{\mathrm{op}}$.
Thus $L(U,V)=H(C_{E})$, with all entropies computed in the same joint
state. Let $F=U'\sqcup V'$ be another finite set of sites and suppose
that $U\subseteq U'$ and $V\subseteq V'$, so that $E\subseteq F$.
For any finite set of sites $W$ disjoint from $F$, strong subadditivity
gives
\[
\begin{aligned}H(C_{E\cup W})-H(C_{E}) & =H(C_{W}\mid C_{E})\\
 & \geq H(C_{W}\mid C_{F})=H(C_{F\cup W})-H(C_{F}).
\end{aligned}
\]
Taking $W=\{x\}$ for $x\notin F$ in either copy of $G$ gives precisely
the submodularity of $L$ as defined in Section~\ref{sec:tree}.

Now fix $U$ and let $V\subseteq V'$. Applying the same inequality
with $E=\varnothing\sqcup V$, $F=\varnothing\sqcup V'$ and $W=U\sqcup\varnothing$
gives
\[
L(U,V)-h_{\Psi}(V)\geq L(U,V')-h_{\Psi}(V').
\]
Similarly, for fixed $V$ and $U\subseteq U'$,
\[
L(U,V)-h_{\Phi}(U)\geq L(U',V)-h_{\Phi}(U').
\]
Both limits therefore exist by the bounds for conditional entropy.

The first limit is at least $c_{\Phi}(U)$. Since $\Psi$ is generating,
for every channel $v:\mathfrak{C}\to M$ there is a net of channels
$v_{i}:\mathfrak{C}\to B_{V_{i}}$ such that $\Psi_{V_{i}}\circ v_{i}\to v$
pointwise ultraweakly. By separate normality in \eqref{eq:pair},
\[
\omega_{\Phi_{U},\Psi_{V_{i}}\circ v_{i}}\longrightarrow\omega_{\Phi_{U},v}\quad\text{in norm on }A_{U}\otimes\mathfrak{C}^{\mathrm{op}}.
\]
Since
\[
\omega_{\Phi_{U},\Psi_{V_{i}}\circ v_{i}}=\omega_{\Phi_{U},\Psi_{V_{i}}}\circ(\mathrm{id}_{A_{U}}\otimes v_{i}^{\mathrm{op}}),
\]
data processing on the second tensor factor gives
\[
H_{\omega_{\Phi_{U},\Psi_{V_{i}}\circ v_{i}}}(A_{U}\mid\mathfrak{C}^{\mathrm{op}})\ge L(U,V_{i})-h_{\Psi}(V_{i})\ge\inf_{V}\big(L(U,V)-h_{\Psi}(V)\big).
\]
Continuity and the infimum over $v$ give equality in the first formula.
Symmetry gives the second. 
\end{proof}
In particular, $h_{\Phi}$ and $c_{\Phi}$ are invariant and submodular.
Indeed, $h_{\Phi}=L(\cdot,\varnothing)$, while $c_{\Phi}$ is the
pointwise limit of the submodular functions $U\mapsto L(U,V)-h_{\Psi}(V)$
as $V\uparrow G$. Invariance of $c_{\Phi}$ follows from $L(gU,gV)=L(U,V)$
and $h_{\Psi}(gV)=h_{\Psi}(V)$, since $gV\uparrow G$ as $V\uparrow G$.
Thus Lemma~\ref{lem:tree} applies to both functions.
\begin{thm}
\label{th:inv} Suppose there exists a generating channel $\Phi$
for which at least one of $f(h_{\Phi})$ and $f(c_{\Phi})$ is finite.
Then the extended real number
\[
I_{\phi}(\alpha)=f(h_{\Phi})-f(c_{\Phi})\in[-\infty,+\infty]
\]
is independent of the choice of such a channel $\Phi$ and of the
free generating set $S$. Therefore, $I_{\phi}(\alpha)$ is invariant
under state-preserving conjugacy.
\end{thm}

\begin{proof}
Lemma~\ref{lem:cond} and Proposition~\ref{prop:exchange} give
the identity 
\[
f(h_{\Phi})+f(c_{\Psi})=f(h_{\Psi})+f(c_{\Phi}).
\]
Suppose that both channels satisfy the hypothesis. If $f(h_{\Phi})$
is finite and $f(c_{\Phi})=-\infty$, the identity forces $f(c_{\Psi})=-\infty$
and hence $f(h_{\Psi})$ is finite. Both differences are then $+\infty$.
Interchanging $h$ and $c$ treats the case of a difference equal
to $-\infty$. If both terms for $\Phi$ are finite, the two terms
for $\Psi$ must also be finite, so we may subtract. Independence
of the free generating set follows from Lemma~\ref{lem:tree}. A
conjugacy transports generating channels and preserves \eqref{eq:pair}. 
\end{proof}
We say that $I_{\phi}(\alpha)$ is defined if a channel as in Theorem~\ref{th:inv}
exists.
\begin{defn}
\label{def:lr} Let $Z=Z(M)$. Whenever $I_{\phi}(\alpha)$, $I_{\phi|_{Z}}(\alpha|_{Z})$
and their sum are defined, we define the normalized $f$-invariant
by
\begin{equation}
f_{\mathrm{lr}}(\alpha,\phi)=\tfrac{1}{2}\big(I_{\phi}(\alpha)+I_{\phi|_{Z}}(\alpha|_{Z})\big).\label{eq:lr}
\end{equation}
\end{defn}

Since a conjugacy carries the center onto the center, Theorem~\ref{th:inv}
shows that $f_{\mathrm{lr}}$ is invariant under state-preserving
conjugacy.

The existence of a generating channel alone does not suffice to ensure
that $I_{\phi}(\alpha)$ is well-defined. Appendix~\ref{app:domain}
gives an example in which $f(h_{\Phi})=f(c_{\Phi})=-\infty$ for every
generating channel $\Phi$.

If $M$ is abelian, the two terms in \eqref{eq:lr} agree. If $M$
is a factor, the second term is zero. The next two examples explain
this normalization. 

\subsection{Example: Actions on probability spaces}\label{sec:probability}
\begin{thm}
\label{th:probability} Let $G$ act by probability-preserving transformations
on $(X,\mu)$ and let $\mathcal{P}=(P_{i})_{i\in K}$ be a finite
generating partition. Write $\alpha$ for the induced action on $M=L^{\infty}(X,\mu)$
and $\phi$ for integration against $\mu$. Then
\[
f_{\mathrm{lr}}(\alpha,\phi)=f(h_{\mathcal{P}}),
\]
where the right-hand side is Bowen’s $f$-invariant of the action.
\end{thm}

\begin{proof}
Put $A=\ell^{\infty}(K)$. For a finite set $U\subset G$ and $w\in K^{U}$
write 
\[
p_{w}=\prod_{g\in U}\alpha_{g}(1_{P_{w_{g}}}),\qquad\Phi_{U}(f)=\sum_{w\in K^{U}}f(w)p_{w}.
\]
These maps define an equivariant homomorphism $\Phi:A^{\otimes G}\to M$.
For a given channel $u:\mathfrak{C}\to M$ choose any state $\rho$
of $\mathfrak{C}$ and put 
\[
v_{U}(c)(w)=\begin{cases}
\mu(p_{w}u(c))/\mu(p_{w}), & \mu(p_{w})>0,\\
\rho(c), & \mu(p_{w})=0.
\end{cases}
\]
Each coordinate of $v_{U}$ is a state, so $v_{U}$ is a channel.
Moreover, $(\Phi_{U}\circ v_{U})(c)$ is the conditional expectation
of $u(c)$ onto the algebra generated by the $p_{w}$. Since $\mathcal{P}$
is generating, these algebras increase to $M$. Thus $\Phi$ is a
generating channel.

The nonzero projections $p_{w}$ are the indicators of the atoms of
the joined partition. Hence
\[
h_{\Phi}(U)=-\sum_{w\in K^{U}}\mu(p_{w})\log\mu(p_{w})=H\left(\bigvee_{g\in U}g\mathcal{P}\right)=h_{\mathcal{P}}(U).
\]

Left and right multiplication by a function agree on $L^{2}(X,\mu)$.
The joint distribution of the two copies is therefore given by
\[
\omega_{\Phi_{U},\Phi_{U}}(1_{\{w\}}\otimes1_{\{w^{\prime}\}}^{\mathrm{op}})=\mu(p_{w}p_{w^{\prime}})=\delta_{w,w^{\prime}}\mu(p_{w}).
\]
Thus the two labels agree almost surely. For $V\supset U$ the left
label on $U$ is the restriction of the right label on $V$ to $U$.
Hence $H(\omega_{\Phi_{U},\Phi_{V}})=h_{\Phi}(V)$, so Lemma~\ref{lem:cond}
gives $c_{\Phi}(U)=0$.

Since $Z(M)=M$, the two terms in \eqref{eq:lr} agree. We conclude
that
\[
f_{\mathrm{lr}}(\alpha,\phi)=I_{\phi}(\alpha)=f(h_{\Phi})=f(h_{\mathcal{P}}).
\]
By Theorem~\ref{th:inv}, this value is independent of the choice
of finite generating partition.
\end{proof}

\subsection{Example: Bernoulli actions}
\begin{thm}
\label{th:bernoulli} Let $\rho$ be a faithful state on a finite-dimensional
$C^{*}$-algebra $A$, and let $\alpha$ be the Bernoulli shift of
$G$ on
\[
(M,\phi)=\overline{\bigotimes}_{g\in G}(A,\rho).
\]
Then
\[
f_{\mathrm{lr}}(\alpha,\phi)=H(\rho).
\]
In particular, for the full tensor product action with base $(M_{d}(\mathbb{C}),\varphi_{D})$
we have $f_{\mathrm{lr}}(\alpha^{D},\psi_{D})=H_{D}$.
\end{thm}

\begin{proof}
Let $\Phi:A^{\otimes G}\to M$ be the canonical inclusion, which is
a generating channel by the product expectation construction. We first
consider the case $A=M_{d}(\mathbb{C})$ and $\rho=\varphi_{D}$.
On one site the standard form is the Hilbert--Schmidt space of matrices,
with state vector $D^{1/2}$. The representation of $A\otimes A^{\mathrm{op}}$
on this space is given by
\[
(x\otimes y^{\mathrm{op}})\xi=x\xi y.
\]
Since $e_{ij}\xi e_{kl}=\xi_{jk}e_{il}$, these operators span the
full matrix algebra on the Hilbert--Schmidt space. In particular,
the joint state has rank-one density, the orthogonal projection onto
$\mathbb{C}D^{1/2}$. Its two marginals are $\varphi_{D}$ and $\varphi_{D}^{\mathrm{op}}$,
each of entropy $H_{D}$.

Since $\psi_{D}$ is a product state, the pairing on the same finite
set $U$ on both sides is the tensor product of these pure states.
Its joint entropy is zero and each marginal has entropy $|U|H_{D}$.
Consequently,
\[
H_{\omega_{\Phi_{U},\Phi_{U}}}(A_{U}\mid A_{U}^{\mathrm{op}})=0-|U|H_{D}=-h_{\Phi}(U).
\]
This attains the lower bound for conditional entropy, so $c_{\Phi}(U)=-h_{\Phi}(U)$.
Since $f(U\mapsto|U|)=1$, we obtain
\[
I_{\psi_{D}}(\alpha^{D})=f(h_{\Phi})-f(c_{\Phi})=H_{D}-(-H_{D})=2H_{D}.
\]
Since $\mathcal{M}_{D}$ is a factor, \eqref{eq:lr} gives $f_{\mathrm{lr}}(\alpha^{D},\psi_{D})=H_{D}$.

In general, write
\[
A=\bigoplus_{i}M_{k_{i}}(\mathbb{C}),\qquad\rho=\sum_{i}p_{i}\varphi_{D_{i}},
\]
where $p_{i}>0$ are the summand weights and $D_{i}$ are the normalized
densities on the summands. Write $H(p)=-\sum_{i}p_{i}\log p_{i}$
for the entropy of the summand weights. The one-site joint state is
a mixture, with weights $p_{i}$, of the pure states just computed
on matching pairs of summands. These states have orthogonal supports,
so the joint entropy is $H(p)$. Take $\Psi=\Phi$ in Lemma~\ref{lem:cond}.
For $V\supset U$, the sites in $V\setminus U$ contribute only their
right marginals. Hence
\[
H(\omega_{\Phi_{U},\Phi_{V}})=|U|H(p)+|V\setminus U|H(\rho).
\]
It follows that
\[
h_{\Phi}(U)=|U|H(\rho),\qquad c_{\Phi}(U)=|U|\big(H(p)-H(\rho)\big).
\]
Thus $I_{\phi}(\alpha)=2H(\rho)-H(p)$.

The one-site centers generate $Z=Z(M)$, since the conditional expectations
of a central element are central in the corresponding finite tensor
products and converge strongly to that element. The action on $Z$
is the classical Bernoulli shift with base distribution $p$. Its
coordinate partition $\mathcal{P}$ satisfies $h_{\mathcal{P}}(U)=|U|H(p)$,
so Theorem~\ref{th:probability} gives $I_{\phi|_{Z}}(\alpha|_{Z})=H(p)$.
Substituting in \eqref{eq:lr}, we obtain
\[
f_{\mathrm{lr}}(\alpha,\phi)=\tfrac{1}{2}\big(2H(\rho)-H(p)+H(p)\big)=H(\rho).
\]
\end{proof}

\section{Local centralizers and entropy estimates}\label{sec:centralizer}

Let $G$ be any countably infinite discrete group. We show that the
generating channel $\Phi$ induced by the conditional expectation
onto $R_{D}$ satisfies
\[
0\leq c_{\Phi}(U)+|U|H_{D}\leq d\log(1+|U|)\qquad(U\subset G\text{ finite}).
\]
This logarithmic bound controls the error terms in the rigidity arguments
of Sections~\ref{sec:coupling} and~\ref{sec:general}. We also
compute $f_{\mathrm{lr}}$ for Connes--Størmer shifts of $\mathbb{F}_{r}$.
It is infinite if $r>1$ and $D$ is nonscalar.

For $U\subset G$ let $M_{D}(U)=\overline{\bigotimes}_{g\in U}(M_{d}(\mathbb{C}),\varphi_{D})$
be the algebra of the sites in $U$ and let $R_{D}(U)=R_{D}\cap M_{D}(U)$.
Write $P_{D}:\mathcal{M}_{D}\to R_{D}$ for the state-preserving expectation.
For $t\in\mathbb{R}$ put $\chi_{t}(\lambda)=\lambda^{it}$ for $\lambda\in\Lambda_{D}$.
On local matrix units one sees that $\sigma_{t}^{\psi_{D}}=\beta_{\chi_{t}}^{D}$.
The only $\lambda$ with $\lambda^{it}=1$ for all $t$ is $1$. Hence
the subgroup $\{\chi_{t}:t\in\mathbb{R}\}$ is dense in $\widehat{\Lambda_{D}}$
by Pontryagin duality. If $p_{j}$ are the distinct spectral projections
of $D^{\otimes|U|}$ for finite $U$, then 
\[
P_{D}(x)=\int_{\widehat{\Lambda_{D}}}\beta_{\chi}^{D}(x)\,d\chi=\sum_{j}p_{j}xp_{j}\qquad(x\in M_{D}(U)),
\]
where $d\chi$ is normalized Haar measure and the integral formula
holds on all of $\mathcal{M}_{D}$.

As $U\uparrow G$ through finite sets, the product expectations onto
$M_{D}(U)$ converge pointwise to the identity in the strong-star
topology. They commute with the modular group, so the local centralizers
$R_{D}(U)$ generate $R_{D}$. Since the state $\varphi_{D}$ on $M_{d}(\mathbb{C})$
is almost periodic, it follows from Vaes and Verraedt \cite[Lemma 2.4]{VV}
that
\begin{equation}
R_{D}(U)'\cap M_{D}(U)=\mathbb{C}1\qquad(U\text{ infinite}).\label{eq:irr}
\end{equation}

Let $A\subset M_{d}(\mathbb{C})$ be a maximal abelian subalgebra
containing $D$. Then the infinite tensor product $\overline{\bigotimes}_{g\in G}A$
is contained in $R_{D}$ and is maximal abelian in $\mathcal{M}_{D}$,
as follows by taking conditional expectations onto finite sets of
sites.

\subsection{Entropy of local centralizers}\label{subsec:local-entropy}

Even for finite $U$, the algebra $R_{D}(U)$ can be strictly larger
than the algebra generated by the one-site centralizers. To describe
it we consider the spectral decomposition of $D^{\otimes|U|}$.

Recall that the eigenvalues of $D\in M_{d}(\mathbb{C})$, listed with
multiplicity, are $d_{1},\dots,d_{d}$. For $n\geq1$, let $I_{1},\dots,I_{n}$
be independent random indices taking values in $\{1,\dots,d\}$ with
$\operatorname{Pr}(I_{j}=i)=d_{i}$. Consider the random variable
\[
d_{I_{1}}\cdots d_{I_{n}}=d_{1}^{k_{1}}\cdots d_{d}^{k_{d}},\qquad k_{i}=\#\{1\leq j\leq n:I_{j}=i\},
\]
and put
\[
b_{D}(n)=H(d_{I_{1}}\cdots d_{I_{n}}),\qquad b_{D}(0)=0,
\]
where $H$ denotes Shannon entropy. Since each of the $d$ exponents
$k_{i}$ belongs to $\{0,\dots,n\}$, the product takes at most $(n+1)^{d}$
distinct values. Consequently,
\[
0\le b_{D}(n)\le d\log(n+1).
\]

Let $\Phi$ be the restriction of $P_{D}$ to the norm closure of
the local matrix algebras. By the construction in Section~\ref{subsec:channels},
$\Phi$ is a generating channel for $\sigma^{D}$. The following finite-block
calculation holds for every countably infinite group $G$.
\begin{lem}
\label{lem:block} Let $U\subset G$ be finite, put $n=|U|$ and write
$B=R_{D}(U)$. For the state $\omega$ on $B\otimes B^{\mathrm{op}}$
given by $\omega(x\otimes y^{\mathrm{op}})=\tau_{D}(xy)$, one has
\[
H(\omega)=b_{D}(n)=H(\tau_{D}|_{Z(B)}),\qquad I_{\omega}(B:B^{\mathrm{op}})=2nH_{D}-b_{D}(n).
\]
For the generating channel $\Phi$ of $\sigma^{D}$ one has
\[
h_{\Phi}(U)=nH_{D},\qquad c_{\Phi}(U)=-nH_{D}+b_{D}(n).
\]
\end{lem}

\begin{proof}
If the distinct eigenvalues of $D^{\otimes n}$ are $\rho_{j}$ with
multiplicities $l_{j}$, then $R_{D}(U)=\bigoplus_{j}M_{l_{j}}(\mathbb{C})$,
with trace weights $t_{j}=l_{j}\rho_{j}$. The numbers $t_{j}$ are
the probabilities of the distinct values $\rho_{j}$ of $d_{I_{1}}\cdots d_{I_{n}}$,
so $H(\tau_{D}|_{Z(B)})=H(t)=b_{D}(n)$. On each matching pair of
summands the normalized trace pairing is the pure vector state of
$l_{j}^{-1/2}1_{l_{j}}$ in Hilbert--Schmidt space. Thus $H(\omega)=H(t)$,
while each marginal has entropy
\[
H(t)+\sum_{j}t_{j}\log l_{j}=-\sum_{j}l_{j}\rho_{j}\log\rho_{j}=nH_{D}.
\]
This gives the formula for the mutual information.

The marginal density for $\Phi_{U}$ is $D^{\otimes n}$. For finite
$V\supset U$, $x\in M_{D}(U)$ and $y\in M_{D}(V)$, we have
\[
\omega_{\Phi_{U},\Phi_{V}}(x\otimes y^{\mathrm{op}})=\tau_{D}(P_{D}(x)P_{D}(y))=\psi_{D}(P_{D}(x)y).
\]
It suffices to consider $y=y_{1}y_{2}$ with $y_{1}\in M_{D}(U)$
and $y_{2}\in M_{D}(V\setminus U)$. Then the last expression factors
as $\psi_{D}(P_{D}(x)y_{1})\psi_{D}(y_{2})$. Thus the right sites
in $V\setminus U$ are independent of the two copies of $U$. On $U$,
the expectation $P_{D}$ compresses to the spectral blocks, so the
two copies are paired by the same mixture of pure states as above.
Hence
\[
H(\omega_{\Phi_{U},\Phi_{V}})=b_{D}(n)+|V\setminus U|H_{D}.
\]
Subtracting $h_{\Phi}(V)=|V|H_{D}$ gives the formula for $c_{\Phi}(U)$
by Lemma~\ref{lem:cond}, whose proof applies to any countable group.
\end{proof}
The following corollary shows that $f_{\mathrm{lr}}$ fails to distinguish
Connes--Størmer shifts associated with nonscalar densities $D$ when
$r\geq2$.
\begin{cor}
\label{cor:centralizer} Suppose that $G=\mathbb{F}_{r}$, $1\le r<\infty$.
Then
\[
f_{\mathrm{lr}}(\sigma^{D},\tau_{D})=\begin{cases}
H_{D}, & r=1\text{ or }D\text{ is scalar},\\
+\infty, & r\ge2\text{ and }D\text{ is nonscalar}.
\end{cases}
\]
\end{cor}

\begin{proof}
Put $a(U)=b_{D}(|U|)$. By Lemma~\ref{lem:block}, $a(U)=c_{\Phi}(U)+|U|H_{D}$,
so $a$ is invariant and submodular. Since $R_{D}$ is a factor, \eqref{eq:lr}
gives
\[
f_{\mathrm{lr}}(\sigma^{D},\tau_{D})=H_{D}-\tfrac{1}{2}f(a).
\]
Taking $k=|B_{n}|$ in the logarithmic bound gives $0\leq a(B_{n})=b_{D}(k)\leq d\log(1+k)=o(k)$.
Thus $f(a)=0$ for $r=1$ by Lemma~\ref{lem:strict}, and $a=0$
whenever $D$ is scalar.

Suppose now that $r\ge2$ and $D$ is nonscalar. We show that $b_{D}(n)\to\infty$.
Choose a nonzero homomorphism $\ell:\Lambda_{D}\to\mathbb{Z}$, possible
since $\Lambda_{D}$ is finitely generated, torsion-free and nontrivial.
Put $Z_{j}=\ell(d_{I_{j}}/d_{1})$ and write $\nu$ for their common
law. The sum $\sum_{j=1}^{n}Z_{j}$ is determined by the product of
eigenvalues, so 
\[
b_{D}(n)\ge-\log\|\nu^{*n}\|_{\infty},\qquad\|\nu^{*n}\|_{\infty}\le\int_{0}^{1}|\widehat{\nu}(s)|^{n}\,ds\longrightarrow0.
\]
Indeed $\nu$ has finite support containing zero and a nonzero integer,
so $|\widehat{\nu}|<1$ almost everywhere. Hence $f(a)=-\infty$ by
Lemma~\ref{lem:strict}, as required.
\end{proof}
Corollary~\ref{cor:centralizer} shows why evaluating $f_{\mathrm{lr}}$
directly on $R_{D}$ cannot always recover $H_{D}$. We next couple
$\mathcal{M}_{D}$ on the left with a maximal abelian subalgebra of
$R_{D}$ on the right.

\section{The invariant $f_{\mathrm{ab}}$}\label{sec:masa}

In this section we again take $G=\mathbb{F}_{r}$, $1\le r<\infty$,
with free generating set $S$. Our goal is to construct a nontrivial
invariant for Connes--Størmer Bernoulli shifts.

\subsection{An inequality for conditional entropy on the tree}

Let $\mathfrak{A}\cong M_{k}(\mathbb{C})$ act on a Hilbert space
with unit vector $\Omega$, and let $N\subseteq\mathfrak{A}'$ be
a von Neumann algebra. Write $\omega=\langle\Omega,\cdot\Omega\rangle$
and denote its restriction to an algebra $\mathfrak{B}$ by $\omega_{\mathfrak{B}}$.
Since $\mathfrak{A}$ is a matrix factor, multiplication identifies
$\mathfrak{A}\vee N$ with $\mathfrak{A}\,\overline{\otimes}\,N$.
With $D_{\mathrm{Ar}}$ denoting Araki relative entropy, put
\[
I(\mathfrak{A}:N)=D_{\mathrm{Ar}}(\omega_{\mathfrak{A}\vee N}\Vert\omega_{\mathfrak{A}}\otimes\omega_{N}),\qquad H(\mathfrak{A}\mid N)=H(\omega_{\mathfrak{A}})-I(\mathfrak{A}:N).
\]

\begin{lem}
\label{lem:cond-chain} (Chain rule and monotonicity) Let $\tau_{\mathfrak{A}}$
be the normalized trace on $\mathfrak{A}$. Then
\[
H(\mathfrak{A}\mid N)=\log k-D_{\mathrm{Ar}}(\omega_{\mathfrak{A}\vee N}\Vert\tau_{\mathfrak{A}}\otimes\omega_{N}).
\]
If $\mathfrak{B}\subseteq(\mathfrak{A}\vee N)'$ is a matrix factor,
then
\[
H(\mathfrak{A}\vee\mathfrak{B}\mid N)=H(\mathfrak{B}\mid N)+H(\mathfrak{A}\mid\mathfrak{B}\vee N).
\]
For every von Neumann subalgebra $N_{0}\subseteq N$ we have $H(\mathfrak{A}\mid N_{0})\geq H(\mathfrak{A}\mid N)$.
If $(N_{i})$ is an increasing net of von Neumann algebras generating
$N$, then $H(\mathfrak{A}\mid N_{i})\downarrow H(\mathfrak{A}\mid N)$.
\end{lem}

\begin{proof}
The chain rule for relative entropy \cite[Section 5.1, (21)]{Longo}
applied to the conditional expectation $\mathrm{id}_{\mathfrak{A}}\otimes\omega_{N}$
onto $\mathfrak{A}$ gives
\[
D_{\mathrm{Ar}}(\omega_{\mathfrak{A}\vee N}\Vert\tau_{\mathfrak{A}}\otimes\omega_{N})=I(\mathfrak{A}:N)+D_{\mathrm{Ar}}(\omega_{\mathfrak{A}}\Vert\tau_{\mathfrak{A}}).
\]
The last term is $\log k-H(\omega_{\mathfrak{A}})$. For the second
formula, apply the same rule to the expectation $\tau_{\mathfrak{A}}\otimes\mathrm{id}_{\mathfrak{B}\vee N}$
onto $\mathfrak{B}\vee N$. Since $\tau_{\mathfrak{A}\vee\mathfrak{B}}=\tau_{\mathfrak{A}}\otimes\tau_{\mathfrak{B}}$,
this gives
\[
\begin{aligned}D_{\mathrm{Ar}}(\omega_{\mathfrak{A}\vee\mathfrak{B}\vee N}\Vert\tau_{\mathfrak{A}}\otimes\tau_{\mathfrak{B}}\otimes\omega_{N}) & =D_{\mathrm{Ar}}(\omega_{\mathfrak{A}\vee\mathfrak{B}\vee N}\Vert\tau_{\mathfrak{A}}\otimes\omega_{\mathfrak{B}\vee N})\\
 & \quad+D_{\mathrm{Ar}}(\omega_{\mathfrak{B}\vee N}\Vert\tau_{\mathfrak{B}}\otimes\omega_{N}).
\end{aligned}
\]
The first formula now gives the chain rule for conditional entropy.
The remaining assertions follow by restricting the two states in $I(\mathfrak{A}:N)$
to $\mathfrak{A}\vee N_{0}$ and $\mathfrak{A}\vee N_{i}$, respectively,
and using monotonicity and continuity from below of relative entropy.
\end{proof}
\begin{lem}
\label{lem:cond-dual} (Duality) Put $N_{1}=(\mathfrak{A}\vee N)'$.
Then
\begin{equation}
H(\mathfrak{A}\mid N)+H(\mathfrak{A}\mid(\mathfrak{A}\vee N)')=0.\label{eq:duality}
\end{equation}
In particular, $-H(\omega_{\mathfrak{A}})\leq H(\mathfrak{A}\mid N)\leq H(\omega_{\mathfrak{A}})$,
with equality in the lower bound if and only if $\omega_{\mathfrak{A}\vee N_{1}}=\omega_{\mathfrak{A}}\otimes\omega_{N_{1}}$.
\end{lem}

\begin{proof}
Write the Hilbert space as $\mathbb{C}^{k}\otimes\mathcal{K}$ with
$\mathfrak{A}=M_{k}(\mathbb{C})\otimes1$. Since $N\subseteq\mathfrak{A}'$,
we have $N=1\otimes N_{0}$ for a von Neumann algebra $N_{0}\subseteq B(\mathcal{K})$.
Thus
\[
\mathfrak{A}\vee N=M_{k}(\mathbb{C})\,\overline{\otimes}\,N_{0},\qquad(\mathfrak{A}\vee N)'=1\otimes N_{0}',
\]
where the commutant of $N_{0}$ is taken on $\mathcal{K}$. For the
vector state $\omega$, the duality formula of Liu and van Luijk \cite[Lemma 3.1, equation (27)]{LvL}
gives, with our normalized trace,
\[
D_{\mathrm{Ar}}(\omega_{\mathfrak{A}\vee N}\Vert\tau_{\mathfrak{A}}\otimes\omega_{N})+D_{\mathrm{Ar}}(\omega_{\mathfrak{A}\vee N_{1}}\Vert\tau_{\mathfrak{A}}\otimes\omega_{N_{1}})=2\log k.
\]
Substituting the trace formula of Lemma~\ref{lem:cond-chain} gives
\eqref{eq:duality}. The upper bound follows from $I(\mathfrak{A}:N)\geq0$.
For the lower bound, duality gives
\[
H(\omega_{\mathfrak{A}})+H(\mathfrak{A}\mid N)=H(\omega_{\mathfrak{A}})-H(\mathfrak{A}\mid N_{1})=I(\mathfrak{A}:N_{1}).
\]
This quantity is nonnegative and vanishes precisely when the two states
in the relative entropy coincide.
\end{proof}
Let $(W_{x})_{x\in T}$ be pairwise commuting matrix factors on the
same Hilbert space, indexed by a countable set $T$. Write $W_{E}=\bigvee_{x\in E}W_{x}$
for $E\subseteq T$, with $W_{\varnothing}=\mathbb{C}1$. For a von
Neumann algebra $N\subseteq W_{T}'$ and finite $U\subseteq T$, put
$h_{N}(U)=H(W_{U}\mid N)$. For finite $U$ and arbitrary $E\subseteq T\setminus U$,
define the conditional mutual information by
\[
I_{N}(U:E)=h_{N}(U)-H(W_{U}\mid N\vee W_{E}).
\]

\begin{lem}
\label{lem:cond-sites} (Submodularity and conditional mutual information)
The function $h_{N}$ is submodular and $h_{N}(\varnothing)=0$. For
disjoint finite sets $U,V\subseteq T$ we have
\[
I_{N}(U:V)=h_{N}(U)+h_{N}(V)-h_{N}(U\cup V).
\]
For fixed finite $U$ and $E\subseteq T\setminus U$, as $V$ increases
through the finite subsets of $E$,
\[
0\leq I_{N}(U:V)\uparrow I_{N}(U:E)\leq2H(\omega_{W_{U}}).
\]
\end{lem}

\begin{proof}
For finite $U$, multiplication identifies $W_{U}$ with $\bigotimes_{x\in U}W_{x}$
since the tensor product is a matrix factor and the multiplication
map is a unital homomorphism. Clearly $h_{N}(\varnothing)=0$. For
disjoint finite $U,V$, Lemma~\ref{lem:cond-chain} gives
\[
h_{N}(U\cup V)-h_{N}(V)=H(W_{U}\mid N\vee W_{V}).
\]
This proves the formula for $I_{N}(U:V)$. By monotonicity, the right-hand
side decreases as $V$ increases. Taking $U=K\setminus F$ and comparing
$V=K\cap F$ with $V=F$ gives
\[
h_{N}(K)-h_{N}(K\cap F)\geq h_{N}(K\cup F)-h_{N}(F)
\]
for any finite $K,F\subseteq T$. Finally, $N\vee W_{V}$ increases
to $N\vee W_{E}$, so Lemma~\ref{lem:cond-chain} gives the asserted
convergence. The bounds follow from monotonicity and Lemma~\ref{lem:cond-dual}.
\end{proof}
The following theorem is a noncommutative analogue of the classical
edge--vertex entropy inequality (see Bowen \cite[Corollary 1.8]{BowenF}
and Gerencsér and Harangi \cite[Theorem 2.3]{GH}). Our proof is inspired
by the entropy decomposition of Csóka, Harangi and Virág \cite[Sections 1.4 and 3]{CHV},
who reveal independent random variables in random order. In our setting,
entropy duality plays the role of independence.

We now take $T=G$ and write $W=W_{G}$. Let $P,Q$ be von Neumann
algebras satisfying
\begin{equation}
P=(Q\vee W)',\qquad Q=(P\vee W)'.\label{eq:galois}
\end{equation}
For $N=P,Q$ put $h_{N}(U)=H(W_{U}\mid N)$ as in Lemma~\ref{lem:cond-sites}.
\begin{thm}
\label{th:cond} (Complementary conditioning algebras) Suppose that
for every finite $U\subset G$ and every $g\in G$,
\[
H(W_{gU}\mid P)=H(W_{U}\mid P),\qquad H(W_{gU}\mid Q)=H(W_{U}\mid Q)
\]
 Then $F_{n}(h_{P}+h_{Q})\geq0$ for every $n$. In particular, $f(h_{P})+f(h_{Q})\geq0$.
\end{thm}

\begin{proof}
\emph{Duality and the total mass.} Put $j=h_{P}+h_{Q}$. We claim
that
\begin{align}
I_{P}(U:G\setminus U)=I_{Q}(U:G\setminus U) & =j(U),\label{eq:mass}\\
I_{P}(U:E)+I_{Q}(U:F) & \le j(U)\label{eq:weak}
\end{align}
where $U$ is finite and, in \eqref{eq:weak}, the sets $U,E,F$ are
pairwise disjoint. To prove \eqref{eq:mass}, observe that
\[
(W_{U}\vee P\vee W_{G\setminus U})'=(P\vee W)'=Q
\]
by \eqref{eq:galois}. Thus \eqref{eq:duality} gives $H(W_{U}\mid P\vee W_{G\setminus U})=-H(W_{U}\mid Q)$.
Subtracting this conditional entropy from $H(W_{U}\mid P)$ gives
the first identity in \eqref{eq:mass}. The other follows by symmetry.

For \eqref{eq:weak} we use the inclusion
\[
Q\vee W_{F}\subseteq(W_{U}\vee P\vee W_{E})',
\]
since $U,E,F$ are pairwise disjoint and $Q=(P\vee W)'$. By monotonicity
under conditioning and \eqref{eq:duality},
\[
H(W_{U}\mid Q\vee W_{F})\geq H(W_{U}\mid(W_{U}\vee P\vee W_{E})')=-H(W_{U}\mid P\vee W_{E}).
\]
Consequently,
\begin{align*}
j(U)-I_{P}(U:E)-I_{Q}(U:F) & =H(W_{U}\mid P\vee W_{E})+H(W_{U}\mid Q\vee W_{F})\geq0
\end{align*}

\emph{Distribution of the mass.} We now construct, for each finite
$U\subset G$, a positive measure $\mu_{U}$ on $\mathbb{R}$ of total
mass $j(U)$. The construction depends on a choice of real numbers
$t_{y}$, $y\in G$, which we will specify later. Put
\[
G_{<t}=\{y:t_{y}<t\},\qquad m_{U}(t)=I_{P}(U:G_{<t}\setminus U).
\]
This function is increasing and left continuous by exhaustion. The
limit at $+\infty$ is $j(U)$ by \eqref{eq:mass}. For the limit
at $-\infty$, first choose a finite $V\subseteq G\setminus U$ so
that $j(U)-I_{Q}(U:V)$ is arbitrarily small. For $t$ below all the
times in $V$, the set $G_{<t}\setminus U$ avoids $V$, so \eqref{eq:weak}
bounds $m_{U}(t)$ by this same quantity. Let $\mu_{U}$ be the measure
given by $\mu_{U}([u,v))=m_{U}(v)-m_{U}(u)$.

For finite $U\subset V$ we claim 
\begin{equation}
\mu_{V}\ge\mu_{U}\quad\text{off }\{t_{y}:y\in V\setminus U\}.\label{eq:dom}
\end{equation}
On an open interval avoiding these times, put $C=(V\setminus U)\cap G_{<t}$,
$D=(V\setminus U)\setminus C$ and $E=G_{<t}\setminus V$. Only $E$
varies. Apply the chain rule first with a finite subset $E_{0}\subseteq E$
in place of $E$. Since every first argument of $I_{P}$ below is
finite, Lemma~\ref{lem:cond-sites} allows us to let $E_{0}\uparrow E$,
giving
\begin{align*}
m_{V}(t)-m_{U}(t) & =I_{P}(C:E)+I_{P}(D:U\cup C\cup E)\\
 & \quad-I_{P}(D:U\cup C)-I_{P}(U:C).
\end{align*}
As $t$ increases, the first two terms are nondecreasing by Lemma~\ref{lem:cond-sites}
and the last two are constant. This proves \eqref{eq:dom}.

\emph{Counting on the tree.} Choose disjoint intervals $J_{s}\subset(0,1)$,
$s\in S\cup S^{-1}$, of positive length, closed on the left and open
on the right. Put $L_{s}=J_{s}+\mathbb{Z}$ and $K_{s}=\mathbb{R}\setminus L_{s}$.
For $s\in S$ choose an increasing homeomorphism $u_{s}$ of $\mathbb{R}$
such that 
\[
u_{s}(t+1)=u_{s}(t)+1,\qquad u_{s}(K_{s^{-1}})=L_{s},\qquad u_{s^{-1}}=u_{s}^{-1}.
\]
For instance lift a piecewise linear orientation-preserving circle
map sending the complementary arc of $J_{s^{-1}}$ onto $J_{s}$.
The half-open convention gives the same identities for the inverse.

Freeness gives an action $y\mapsto u_{y}$. Put $t_{y}=u_{y}(0)$.
Reading a reduced word from right to left shows that its time belongs
to $L_{s}$ if its first letter is $s$. Since $G_{<u_{s}(t)}=sG_{<t}$,
translation invariance gives $m_{sU}(u_{s}(t))=m_{U}(t)$, hence $\mu_{sU}=(u_{s})_{*}\mu_{U}$.

Take $U=B_{n}$ and $s\in S$. All words in $sU\setminus U$ begin
with $s$. Apply \eqref{eq:dom} first to $U\subset U_{s}$, then
to $U\subset s^{-1}U_{s}$. The two bounds are 
\begin{align*}
\mu_{U_{s}}(K_{s}) & \ge\mu_{U}(K_{s}),\\
\mu_{U_{s}}(L_{s}) & =\mu_{s^{-1}U_{s}}(K_{s^{-1}})\ge\mu_{U}(K_{s^{-1}}).
\end{align*}
Since $K_{s}$ and $L_{s}$ partition $\mathbb{R}$, adding these
inequalities gives
\[
j(U_{s})=\mu_{U_{s}}(\mathbb{R})\geq\mu_{U}(K_{s})+\mu_{U}(K_{s^{-1}}).
\]
The sets $L_{s}$, $s\in S\cup S^{-1}$, are pairwise disjoint. Hence
every point of $\mathbb{R}$ belongs to at least $2r-1$ of their
complements $K_{s}$. Summing over $s\in S$, we obtain
\[
\begin{aligned}\sum_{s\in S}j(U_{s}) & \geq\sum_{s\in S\cup S^{-1}}\mu_{U}(K_{s})\\
 & =\int_{\mathbb{R}}\sum_{s\in S\cup S^{-1}}\mathbf{1}_{K_{s}}(t)\,d\mu_{U}(t)\\
 & \geq(2r-1)\mu_{U}(\mathbb{R})=(2r-1)j(U).
\end{aligned}
\]
Since $U=B_{n}$ and $j=h_{P}+h_{Q}$, this gives
\[
0\leq(1-2r)j(U)+\sum_{s\in S}j(U_{s})=F_{n}(j)=F_{n}(h_{P})+F_{n}(h_{Q}).
\]

Both $h_{P}$ and $h_{Q}$ are invariant by hypothesis and submodular
by Lemma~\ref{lem:cond-sites}. Hence Lemma~\ref{lem:tree} gives
\[
F_{n}(h_{P})\downarrow f(h_{P}),\qquad F_{n}(h_{Q})\downarrow f(h_{Q}).
\]
Since the sum is nonnegative for every $n$, the first sequence is
bounded below by $-F_{0}(h_{Q})$ and the second by $-F_{0}(h_{P})$.
Both limits are finite. Taking limits gives $f(h_{P})+f(h_{Q})\geq0$.
\end{proof}

\subsection{The invariant $f_{\mathrm{ab}}$ via maximal abelian subalgebras}\label{subsec:fab}

For a single automorphism, Connes and Størmer \cite[Remark 5]{CS}
considered the supremum of the classical entropy over all invariant
abelian subalgebras. They observed that it gives the base entropy
for their Bernoulli shifts. In higher rank we require maximal abelianness.
The Ornstein--Weiss example in Appendix~\ref{sec:st} shows why
this restriction matters.

Recall that every maximal abelian von Neumann subalgebra (MASA) $C$
of the centralizer $M^{\psi}$ of a faithful normal almost periodic
state $\psi$ on $M$ is maximal abelian in $M$. Indeed, $N=C'\cap M$
is globally invariant under $\sigma^{\psi}$, so $\psi|_{N}$ is almost
periodic with centralizer $N\cap M^{\psi}=C$. Since $C$ is central
in $N$, applying Connes’s theorem \cite[Théorème 10]{Connes72}
to $\psi|_{N}$ gives
\[
N=C'\cap N\subseteq C.
\]

\begin{defn}
Let $\sigma$ be a trace-preserving action of $G$ on a finite factor
$M$ with normalized trace $\tau$. Define
\[
f_{\mathrm{ab}}(\sigma)=\sup_{C}f(\sigma|_{C}),
\]
where $C$ ranges over the $\sigma$-invariant maximal abelian subalgebras
of $M$ for which $\sigma|_{C}$ admits a finite generating partition,
and $f(\sigma|_{C})$ denotes Bowen’s $f$-invariant with respect
to $\tau|_{C}$. We take the supremum of the empty family to be $-\infty$.
\end{defn}

A conjugacy carries invariant MASAs to invariant MASAs and conjugates
the restricted actions. Thus $f_{\mathrm{ab}}$ is a conjugacy invariant.
\begin{thm}
\label{th:masa} For the Connes--Størmer shift of $G$ one has $f_{\mathrm{ab}}(\sigma^{D})=H_{D}$.
In fact, the supremum in the definition of $f_{\mathrm{ab}}$ is attained
on the product diagonal $\overline{\bigotimes}_{g\in G}A_{0}$, where
$A_{0}\subset M_{d}(\mathbb{C})$ is a maximal abelian subalgebra
containing $D$.
\end{thm}

\begin{proof}
Let $C$ be a $\sigma^{D}$-invariant MASA in $R_{D}$ and let $\mathcal{P}=(p_{i})_{i\in I}$
be a finite generating partition for $\sigma^{D}|_{C}$. On $L^{2}(\mathcal{M}_{D},\psi_{D})$
let $\Omega=\xi_{\psi_{D}}$ and $J=J_{\psi_{D}}$. By the preceding
discussion, $C$ is maximal abelian in $\mathcal{M}_{D}$. Hence 
\[
W=\mathcal{M}_{D},\qquad P=Q=JCJ,\qquad(W\vee P)'=P
\]
satisfy \eqref{eq:galois}. Put $h_{JCJ}(U)=H(M_{D}(U)\mid JCJ)$.
We will show that
\[
H_{D}-f(\sigma^{D}|_{C})=f(h_{JCJ})\geq0.
\]
The inequality follows from Theorem~\ref{th:cond} since the two
conditioning algebras coincide. To prove the identity we compute the
joint entropy of a block of left sites and a block of right labels
in two orders.

For finite $V\subset G$ and $w\in I^{V}$, put
\[
p_{w}=\prod_{g\in V}\sigma_{g}^{D}(p_{w_{g}}),\qquad h_{\mathcal{P}}(V)=H\big((\tau_{D}(p_{w}))_{w\in I^{V}}\big).
\]
Since $\mathcal{P}$ is generating, $f(\sigma^{D}|_{C})=f(h_{\mathcal{P}})$.
For finite $U\subset G$, define a state on $M_{D}(U)\otimes\ell^{\infty}(I^{V})$
by
\[
\lambda_{U,V}(x\otimes f)=\sum_{w\in I^{V}}f(w)\langle\Omega,xJp_{w}J\Omega\rangle.
\]
To apply Proposition~\ref{prop:exchange} to $(U,V)\mapsto H(\lambda_{U,V})$,
we show that
\begin{align*}
\lim_{V\uparrow G}\big(H(\lambda_{U,V})-h_{\mathcal{P}}(V)\big) & =h_{JCJ}(U),\\
\lim_{U\uparrow G}\big(H(\lambda_{U,V})-|U|H_{D}\big) & =0.
\end{align*}
The first limit follows from Lemma~\ref{lem:cond-chain} since the
algebras generated by $\{Jp_{w}J:w\in I^{V}\}$ increase to $JCJ$.
For the second, fix $V$ and let $E_{U}$ be the product expectation
onto $M_{D}(U)$. The operators $E_{U}(p_{w})$ form a measurement
on the left. The probability of correctly predicting the word on the
right is 
\[
\sum_{w\in I^{V}}\langle\Omega,E_{U}(p_{w})Jp_{w}J\Omega\rangle\longrightarrow\sum_{w\in I^{V}}\psi_{D}(p_{w})=1,
\]
since $Jp_{w}J\Omega=p_{w}\Omega$. Data processing and Fano's inequality
give the upper bound tending to zero. The lower bound follows by conditioning
also on an identical classical copy.

Consequently \eqref{eq:exchange} reads 
\[
H_{D}=f(h_{\mathcal{P}})+f(h_{JCJ})\geq f(h_{\mathcal{P}})=f(\sigma^{D}|_{C}).
\]
For the product diagonal, take $\mathcal{P}$ to consist of the minimal
projections of $A_{0}$ at the identity site. Independence gives $h_{\mathcal{P}}(U)=|U|H_{D}$,
so \eqref{eq:card} yields equality. 
\end{proof}
The formula for $f_{\mathrm{lr}}$ in Theorem~\ref{th:main} was
proved in Theorem~\ref{th:bernoulli}. If $\sigma^{D}$ and $\sigma^{E}$
are conjugate, then by the conjugacy invariance of $f_{\mathrm{ab}}$
and Theorem~\ref{th:masa},
\[
H_{D}=f_{\mathrm{ab}}(\sigma^{D})=f_{\mathrm{ab}}(\sigma^{E})=H_{E}.
\]
A conjugacy of the full tensor product actions preserves the product
states and hence restricts to a conjugacy of the Connes--Størmer
shifts. This proves Theorem~\ref{th:main}.

\section{Rigidity for free groups}\label{sec:coupling}

In this section we prove Theorem~\ref{th:general} for $G=\mathbb{F}_{r}$,
$2\le r<\infty$. Fix a conjugacy $\theta:R_{D}\to R_{E}$. We use
$\theta$ to place the two full tensor product actions on one Hilbert
space so that the left and right actions of the centralizers agree
on a single vector. The free group assumption enters in the proof
of cyclicity in Section~\ref{subsec:cyclicity}. The coupling construction,
Lemma~\ref{lem:corner} and Proposition~\ref{prop:lift} apply to
any countably infinite group and will be used again in Section~\ref{sec:general}.

\subsection{The coupling}

On the tensor product of the two local algebras, with the second taken
opposite, put 
\begin{equation}
\omega(x\otimes y^{\mathrm{op}})=\tau_{E}\big((\theta\circ P_{D})(x)P_{E}(y)\big).\label{eq:omega}
\end{equation}
This is the trace pairing on $R_{E}$ composed with two channels.
Let $(\pi_{\omega},\mathcal{H},\Omega)$ be the GNS representation
of $\omega$ and put
\[
X(x)=\pi_{\omega}(x\otimes1),\qquad Y(y)=\pi_{\omega}(1\otimes y^{\mathrm{op}}).
\]
The two tensor factors commute, so $[X(x),Y(y)]=0$. Since $y^{\mathrm{op}}z^{\mathrm{op}}=(zy)^{\mathrm{op}}$
in the opposite algebra, we have
\[
Y(y)Y(z)=\pi_{\omega}(1\otimes(zy)^{\mathrm{op}})=Y(zy).
\]
The left action $X$ and the right action $Y$ extend normally and
faithfully to $\mathcal{M}_{D}$ and $\mathcal{M}_{E}$, respectively.
Indeed, for $x\ge0$, 
\[
\langle Y(y)\Omega,X(x)Y(y)\Omega\rangle\le\|y\|^{2}\psi_{D}(x).
\]
Taking local left translates and polarizing gives normal matrix coefficients
on a dense subspace. Faithfulness follows from the marginals.

Write $X_{U}=X(M_{D}(U))$ and $Y_{U}=Y(M_{E}(U))$. Let $U_{g}$
implement the simultaneous shifts, with $U_{g}\Omega=\Omega$. The
key identity, obtained by computing the squared norm of the difference
in \eqref{eq:omega}, is 
\begin{equation}
X(a)\Omega=Y(\theta(a))\Omega\qquad(a\in R_{D}).\label{eq:mirror}
\end{equation}

Recall from Section~\ref{subsec:local-entropy} that $b_{D}(|U|)$
is the entropy of the restriction of $\tau_{D}$ to the center of
$R_{D}(U)$ and that $b_{D}(|U|)\leq d\log(1+|U|)$. We use the analogous
notation for $E$.
\begin{lem}
\label{lem:local} For every finite $U\subset G$,
\[
|U|H_{D}+H(X_{U}\mid Y_{G})=b_{D}(|U|),\qquad|U|H_{E}+H(Y_{U}\mid X_{G})=b_{E}(|U|).
\]
\end{lem}

\begin{proof}
Write $\Phi_{D},\Phi_{E}$ for the restrictions of $P_{D},P_{E}$
to the respective norm closures of the local algebras. Then $\theta\circ\Phi_{D}$
and $\Phi_{E}$ are generating channels for the same action on $(R_{E},\tau_{E})$.
Their standard form pairing is precisely \eqref{eq:omega}. For finite
$U,V$ the algebras $X_{U},Y_{V}$ represent the two finite tensor
factors in this pairing. Thus
\begin{align*}
H(X_{U}\mid Y_{G}) & =\lim_{V\uparrow G}H(X_{U}\mid Y_{V})\\
 & =\lim_{V\uparrow G}\big(H(X_{U}\vee Y_{V})-|V|H_{E}\big)\\
 & =c_{\theta\circ\Phi_{D}}(U)=c_{\Phi_{D}}(U)=-|U|H_{D}+b_{D}(|U|).
\end{align*}
The first equality follows from Lemma~\ref{lem:cond-chain}. Lemma~\ref{lem:cond}
identifies the second limit with $c_{\theta\circ\Phi_{D}}(U)$, since
its proof applies to any countable group.

To see why $c_{\theta\circ\Phi_{D}}(U)=c_{\Phi_{D}}(U)$, fix a finite-dimensional
algebra $\mathfrak{C}$. The map $v\mapsto\theta\circ v$ is a bijection
from channels $\mathfrak{C}\to R_{D}$ to channels $\mathfrak{C}\to R_{E}$,
with inverse $w\mapsto\theta^{-1}\circ w$. Since $\theta$ preserves
the trace, for $x\in M_{D}(U)$ and $z\in\mathfrak{C}$ we have
\[
\tau_{E}\big((\theta\circ\Phi_{D})(x)(\theta\circ v)(z)\big)=\tau_{D}\big(\Phi_{D}(x)v(z)\big).
\]
Thus corresponding channels give the same joint state on $M_{D}(U)\otimes\mathfrak{C}^{\mathrm{op}}$
and hence the same conditional entropy. Taking the infimum over $\mathfrak{C}$
and $v$ gives the claimed equality. Finally, Lemma~\ref{lem:block}
gives $c_{\Phi_{D}}(U)=-|U|H_{D}+b_{D}(|U|)$. Interchanging the two
sides proves the second identity.
\end{proof}

\subsection{Cyclicity of $\Omega$}\label{subsec:cyclicity}

In this subsection assume that $G=\mathbb{F}_{r}$ with $2\le r<\infty$.
Taking commutants on $\mathcal{H}$, put
\[
Q=(X_{G}\vee Y_{G})',\qquad P=Z(X_{G}\vee Y_{G}).
\]
The commuting matrix factors $X_{\{x\}}\vee Y_{\{x\}}$, $x\in G$,
generate $X_{G}\vee Y_{G}$. Thus $P$ and $Q$ satisfy \eqref{eq:galois}
for this family. This choice avoids any assumption of purity for the
state \eqref{eq:omega}.

In the notation of Section~\ref{sec:masa}, we have
\[
h_{N}(U)=H(X_{U}\vee Y_{U}\mid N)\qquad(N=P,Q).
\]
The simultaneous shifts preserve the state and both conditioning algebras,
so these functions are invariant. Theorem~\ref{th:cond} gives
\begin{equation}
0\le f(h_{P})+f(h_{Q}).\label{eq:sum}
\end{equation}
Each $f(h_{N})$ is bounded above by $F_{0}(h_{N})$, so \eqref{eq:sum}
implies that both are finite. We estimate them by taking the limits
in Proposition~\ref{prop:exchange} in opposite orders.

For finite $U\subset G$ set 
\begin{align}
d_{X}(U) & =|U|H_{D}+H(X_{U}\mid Q\vee Y_{G}),\label{eq:dx}\\
d_{Y}(U) & =|U|H_{E}+H(Y_{U}\mid P\vee X_{G}).\label{eq:dy}
\end{align}
By duality, monotonicity under conditioning and Lemma~\ref{lem:local},
\[
0\le d_{X}(U)\le|U|H_{D}+H(X_{U}\mid Y_{G})=b_{D}(|U|).
\]
Similarly $0\le d_{Y}(U)\le b_{E}(|U|)$. Both functions are invariant
since the simultaneous shifts preserve the state and the conditioning
algebras. Submodularity follows from Lemma~\ref{lem:cond-sites}
since the terms proportional to $|U|$ are additive on disjoint sets.
In particular,
\[
0\le d_{X}(U)+d_{Y}(U)\le(d+b)\log(1+|U|).
\]

\begin{prop}
\label{prop:cyclic} Both functions $d_{X},d_{Y}$ vanish identically.
In particular 
\[
\overline{(Q\vee Y_{G})\Omega}=\mathcal{H}.
\]
\end{prop}

\begin{proof}
The sum $d_{X}+d_{Y}$ is nonnegative, invariant and submodular. Taking
$U=B_{n}$ and writing $k=|B_{n}|$, we obtain
\[
0\leq(d_{X}+d_{Y})(B_{n})\leq b_{D}(k)+b_{E}(k)\leq(d+b)\log(1+k)=o(k).
\]
Thus $(d_{X}+d_{Y})(B_{n})=o(|B_{n}|)$. Since $r>1$, Corollary~\ref{cor:vanishing}
reduces the first assertion to proving that
\[
f(d_{X}+d_{Y})\geq0.
\]
By \eqref{eq:sum}, it suffices to bound $f(h_{P})+f(h_{Q})$ from
above by $f(d_{X}+d_{Y})$. We do this by applying Proposition~\ref{prop:exchange}
in opposite orders to the two terms, so that the contributions of
the base entropies cancel.

To compute $f(h_{Q})$, take
\[
L(U,V)=H(X_{U}\vee Y_{V}\mid Q)
\]
in Proposition~\ref{prop:exchange}. The simultaneous shifts preserve
$Q$ and the vector state, so $L$ is invariant. Applying Lemma~\ref{lem:cond-sites}
to the two families of sites indexed by $G\sqcup G$ gives submodularity.
The diagonal and the second marginal are
\[
L(U,U)=h_{Q}(U),\qquad L(\varnothing,V)=H(Y_{V}\mid Q).
\]
For fixed $U$, the chain rule and continuity under increasing conditioning
algebras (Lemma~\ref{lem:cond-chain}) give
\[
\begin{aligned}c(U) & =\lim_{V\uparrow G}\big(L(U,V)-L(\varnothing,V)\big)\\
 & =\lim_{V\uparrow G}H(X_{U}\mid Q\vee Y_{V})\\
 & =H(X_{U}\mid Q\vee Y_{G})=d_{X}(U)-|U|H_{D},
\end{aligned}
\]
where the last equality is \eqref{eq:dx}. Similarly, the other limit
in Proposition~\ref{prop:exchange} is $H(Y_{V}\mid Q\vee X_{G})$.
Both limits are finite by Lemma~\ref{lem:cond-dual}.

We now use the last equality in \eqref{eq:exchange}, which corresponds
to exhausting the $Y$-sites first. It gives
\[
\begin{aligned}f(h_{Q}) & =f\big(U\mapsto L(U,U)\big)=f\big(L(\varnothing,\cdot)\big)+f(c)\\
 & =f\big(V\mapsto H(Y_{V}\mid Q)\big)+f(d_{X})-H_{D}.
\end{aligned}
\]
Indeed, \eqref{eq:card} gives $F_{n}(U\mapsto|U|)=1$ for every $n$,
so $F_{n}(c)=F_{n}(d_{X})-H_{D}$ and hence $f(c)=f(d_{X})-H_{D}$.
By Lemma~\ref{lem:tree},
\[
f\big(V\mapsto H(Y_{V}\mid Q)\big)\leq H(Y_{\{e\}}\mid Q)\leq H_{E}.
\]

To compute $f(h_{P})$, take $L(U,V)=H(X_{U}\vee Y_{V}\mid P)$ in
Proposition~\ref{prop:exchange} and exhaust the $X$-sites first.
By the chain rule and \eqref{eq:dy},
\[
\begin{aligned}d(V) & =\lim_{U\uparrow G}\big(L(U,V)-L(U,\varnothing)\big)\\
 & =H(Y_{V}\mid P\vee X_{G})=d_{Y}(V)-|V|H_{E}.
\end{aligned}
\]
Thus \eqref{eq:exchange} gives
\[
f(h_{P})=f\big(L(\cdot,\varnothing)\big)+f(d)=f\big(U\mapsto H(X_{U}\mid P)\big)+f(d_{Y})-H_{E}.
\]
The first term is at most $H_{D}$ by the same argument. Combining
the two estimates gives
\begin{equation}
f(h_{Q})\le H_{E}-H_{D}+f(d_{X}),\qquad f(h_{P})\le H_{D}-H_{E}+f(d_{Y}).\label{eq:upper}
\end{equation}
The marginal estimates use only the entropies at a single site. In
Section~\ref{sec:general} the same argument will apply to the mean
entropies of random blocks. Adding these inequalities and using \eqref{eq:sum},
we get
\[
0\leq f(h_{P})+f(h_{Q})\leq f(d_{X})+f(d_{Y})=f(d_{X}+d_{Y}),
\]
where the last equality follows by passing to the limit in $F_{n}(d_{X})+F_{n}(d_{Y})=F_{n}(d_{X}+d_{Y})$.
Corollary~\ref{cor:vanishing} now gives $d_{X}+d_{Y}=0$. Both summands
are nonnegative, so each vanishes identically.

\emph{Cyclicity.} We show that the projection onto $\overline{(Q\vee Y_{G})\Omega}$
commutes with every $X_{U}$. Put $N=Q\vee Y_{G}$, $\mathfrak{A}=X_{U}$
for finite $U$, and $M=(\mathfrak{A}\vee N)'$. Since $d_{X}(U)=0$,
we have $H(\mathfrak{A}\mid N)=-H(\omega_{\mathfrak{A}})$. Lemma~\ref{lem:cond-dual}
therefore gives
\[
\omega_{\mathfrak{A}\vee M}=\omega_{\mathfrak{A}}\otimes\omega_{M}.
\]
Factor out the matrix algebra $\mathfrak{A}$, so $N'=\mathfrak{A}\vee M$.
The first marginal $\omega_{\mathfrak{A}}$ is faithful. If $s$ denotes
the support of a normal state, then 
\[
s(\omega_{N'})=s(\omega_{\mathfrak{A}})\otimes s(\omega_{M})=1_{\mathfrak{A}}\otimes s(\omega_{M}).
\]
This is the projection onto $\overline{N\Omega}$. It commutes with
$X_{U}$ for every $U$, and with $Y_{G}\subset N$. Joint cyclicity
proves the claim. 
\end{proof}
The extra conditioning in \eqref{eq:dy} is essential when $E$ is
nonscalar. Indeed, if the center $P$ of $X_{G}\vee Y_{G}$ were trivial,
Lemma~\ref{lem:local} would give $d_{Y}(\{e\})=b_{E}(1)>0$, contradicting
Proposition~\ref{prop:cyclic}.

\subsection{Identification of the coupling representation}

For $T\subset G$ let $\Pi_{T}$ be the projection onto the vectors
$\xi\in\mathcal{H}$ satisfying 
\begin{equation}
X(\theta^{-1}(a))\xi=Y(a)\xi\qquad(a\in R_{E}(T)).\label{eq:central}
\end{equation}
We formulate the next observation for an infinite subset $\mathcal{V}$
so that it can be used again in Section~\ref{sec:general}.
\begin{lem}
\label{lem:standard} Let $\mathcal{V}\subseteq G$ be infinite. Suppose
that $\Omega$ is cyclic for the von Neumann algebra $Y_{\mathcal{V}}\vee(X_{G}\vee Y_{\mathcal{V}})'$
on $\mathcal{H}$. Then there is a unitary identification
\[
\mathcal{H}\simeq L^{2}(M_{E}(\mathcal{V}),\psi_{E}|_{M_{E}(\mathcal{V})})\otimes\overline{(X_{G}\vee Y_{\mathcal{V}})'\Omega}
\]
under which $Y_{\mathcal{V}}$ acts by the standard right representation
and $X(\theta^{-1}(R_{E}(\mathcal{V})))$ by the standard left representation
on the first tensor factor. For every infinite $T\subseteq\mathcal{V}$,
the projection $\Pi_{T}$ defined by \eqref{eq:central} is the tensor
product of the rank-one projections onto the state vectors at the
sites in $T$ and the identity operators on all remaining factors.
\end{lem}

\begin{proof}
Put $\mathcal{H}_{\mathcal{V}}=\overline{Y_{\mathcal{V}}\Omega}$.
By \eqref{eq:omega},
\[
\langle\Omega,Y(y)\Omega\rangle=\psi_{E}(y)\qquad(y\in M_{E}(\mathcal{V})).
\]
Thus the vector state on $Y_{\mathcal{V}}$ is the product state on
the opposite algebra $M_{E}(\mathcal{V})^{\mathrm{op}}$. By uniqueness
of the GNS representation, we may identify $\mathcal{H}_{\mathcal{V}}$
with $L^{2}(M_{E}(\mathcal{V}),\psi_{E}|_{M_{E}(\mathcal{V})})$ so
that $\Omega$ corresponds to the product state vector and $Y(y)$
acts by the standard right representation $J_{\mathcal{V}}y^{*}J_{\mathcal{V}}$,
where $J_{\mathcal{V}}$ is the modular conjugation.

For $a\in R_{E}(\mathcal{V})$, \eqref{eq:mirror} and the centralizer
property give
\[
X(\theta^{-1}(a))\Omega=Y(a)\Omega=a\Omega.
\]
Since $X(\theta^{-1}(a))$ and left multiplication by $a$ both commute
with $Y_{\mathcal{V}}$, they agree on $Y_{\mathcal{V}}\Omega$ and
hence on $\mathcal{H}_{\mathcal{V}}$. The two actions there have
scalar joint commutant by \eqref{eq:irr}.

Let $e_{\mathcal{V}}$ project onto $\mathcal{H}_{\mathcal{V}}$.
For $q,q'\in(X_{G}\vee Y_{\mathcal{V}})'$, the compression of $q^{*}q'$
to $\mathcal{H}_{\mathcal{V}}$ commutes with both actions and is
therefore scalar. Evaluating at $\Omega$ gives
\[
e_{\mathcal{V}}q^{*}q'e_{\mathcal{V}}=\langle q\Omega,q'\Omega\rangle e_{\mathcal{V}}.
\]
Consequently the map 
\[
\mathcal{H}_{\mathcal{V}}\otimes\overline{(X_{G}\vee Y_{\mathcal{V}})'\Omega}\longrightarrow\mathcal{H},\qquad\xi\otimes q\Omega\longmapsto q\xi
\]
is isometric. Its range contains $qY(y)\Omega$ for all $q\in(X_{G}\vee Y_{\mathcal{V}})'$
and $y\in M_{E}(\mathcal{V})$, so the cyclicity hypothesis makes
it surjective.

A vector satisfying \eqref{eq:central} is invariant under finite
permutations of $T$. In the product orthonormal basis starting with
the state vector at each site, every nonconstant label of finite support
on $T$ has infinite orbit. Only the product vector survives there,
and that vector is central for $R_{E}(T)$. 
\end{proof}
For $G=\mathbb{F}_{r}$ with $2\le r<\infty$, Proposition~\ref{prop:cyclic}
gives precisely the cyclicity required in Lemma~\ref{lem:standard}
for $\mathcal{V}=G$. Using the same basis of vectors with finite
support, we obtain 
\begin{equation}
\Pi_{G\setminus K}\uparrow1\qquad(K\uparrow G,\ K\text{ finite}).\label{eq:tails}
\end{equation}
This is the only consequence of the free group calculation needed
to compare individual eigenvalues.

\subsection{Equality of the ratio groups}\label{subsec:ratios}

The arguments in this subsection and the next are similar to those
of \cite{Popa}, \cite{PSV}, and \cite{CS}, but we include them
for completeness.

For $\lambda>0$ write 
\[
\mathcal{M}_{D}(\lambda)=\{x\in\mathcal{M}_{D}:\sigma_{t}^{\psi_{D}}(x)=\lambda^{it}x\text{ for all }t\in\mathbb{R}\}.
\]
Here $\sigma_{t}^{\psi_{D}}$ denotes the modular automorphism group.
We call elements of this space homogeneous of eigenvalue $\lambda$.
The space is nonzero exactly for $\lambda\in\Lambda_{D}$. For a partial
isometry $v$ in this space its support projections$p=v^{*}v$, $q=vv^{*}$
belong to the centralizer $R_{D}$, and $\tau_{D}(q)=\lambda\tau_{D}(p)$.

Conjugation by $v$ gives an isomorphism
\[
pR_{D}p\longrightarrow qR_{D}q,\qquad a\longmapsto vav^{*}.
\]

For each $\lambda\in\Lambda_{D}$ we seek a nonzero partial isometry
$v\in\mathcal{M}_{D}(\lambda)$ such that the isomorphism induced
by $\theta$,
\[
\theta(p)R_{E}\theta(p)\longrightarrow\theta(q)R_{E}\theta(q),\qquad\theta(a)\longmapsto\theta(vav^{*}),
\]
is implemented by a partial isometry $w\in\mathcal{M}_{E}(\lambda)$.
Equivalently, we require
\begin{equation}
w^{*}w=\theta(p),\quad ww^{*}=\theta(q),\quad w\theta(a)w^{*}=\theta(vav^{*})\qquad\forall a\in pR_{D}p.\label{eq:matched}
\end{equation}
Since $w\ne0$, this implies $\lambda\in\Lambda_{E}$. In Section~\ref{sec:lift}
we use the pairs $v,w$ to extend $\theta$ to an isomorphism $\mathcal{M}_{D}\to\mathcal{M}_{E}$.
\begin{lem}
\label{lem:corner} Let $G$ be any countably infinite group. Suppose
that $x\in\mathcal{M}_{D}(\lambda)$ and $\Pi_{G\setminus K}X(x)\Omega\ne0$
for some finite $K\subset G$. Then \eqref{eq:matched} has a solution
at $\lambda$. 
\end{lem}

\begin{proof}
Write $B=\theta^{-1}(R_{E}(G\setminus K))$. The projection $\Pi_{G\setminus K}$
is the invariant vector projection for the representation 
\[
\mathcal{U}(B)\ni u\longmapsto X(u)Y(\theta(u)^{*}).
\]
By \eqref{eq:mirror}, the projected vector is the point of least
norm in the closed convex hull of $\{X(uxu^{*})\Omega:u\in\mathcal{U}(B)\}$.
The convex combinations of operators are uniformly bounded. Passing
to an ultraweak cluster point along a net realizing the projection
gives 
\[
X(z)\Omega=\Pi_{G\setminus K}X(x)\Omega,\qquad0\ne z\in\mathcal{M}_{D}(\lambda)\cap B'.
\]
Here $z$ commutes with $B$ by invariance and faithfulness of the
first marginal.

Let $e_{ij}$ be matrix units in the product eigenbasis of $M_{E}(K)$.
Put $q_{i}=\theta^{-1}(e_{ii})$ and choose $i,j$ such that $t=q_{i}zq_{j}\ne0$.
Since $e_{jj}$ has rank one in $M_{E}(K)$, compression gives $e_{jj}\mathcal{M}_{E}e_{jj}=e_{jj}M_{E}(G\setminus K)$.
Taking fixed points of the modular group gives
\[
e_{jj}R_{E}e_{jj}=e_{jj}R_{E}(G\setminus K).
\]
Thus $q_{j}R_{D}q_{j}=q_{j}B$. Since $t$ commutes with $B$, the
operator $t^{*}t\in q_{j}R_{D}q_{j}$ commutes with this entire corner.
Similarly $tt^{*}$ is scalar in the $i$-th corner. Thus, for some
$c>0$, 
\[
t^{*}t=cq_{j},\qquad tt^{*}=cq_{i},\qquad\lambda=\frac{\tau_{D}(q_{i})}{\tau_{D}(q_{j})}=\frac{\tau_{E}(e_{ii})}{\tau_{E}(e_{jj})}.
\]
The last ratio is the eigenvalue of $w=e_{ij}$. Put $v=c^{-1/2}t$.
For every $a\in B$ we have 
\[
v(q_{j}a)v^{*}=q_{i}a,\qquad w(e_{jj}\theta(a))w^{*}=e_{ii}\theta(a).
\]
Since $q_{j}B=q_{j}R_{D}q_{j}$, these identities give \eqref{eq:matched}. 
\end{proof}
\begin{thm}
\label{th:ratios} Let $G=\mathbb{F}_{r}$ with $2\le r<\infty$.
If the Connes--Størmer shifts $\sigma^{D}$ and $\sigma^{E}$ are
conjugate, then $\Lambda_{D}=\Lambda_{E}$.
\end{thm}

\begin{proof}
For $\lambda\in\Lambda_{D}$, \eqref{eq:tails} and Lemma~\ref{lem:corner}
applied to a local matrix unit of eigenvalue $\lambda$ give a solution
of \eqref{eq:matched}, hence $\lambda\in\Lambda_{E}$. Apply the
same argument to $\theta^{-1}$.
\end{proof}
This proves the first assertion of Theorem~\ref{th:general} for
nonabelian free groups of finite rank.

We used the assumption $r\geq2$ only in Proposition~\ref{prop:cyclic}.
There we applied Corollary~\ref{cor:vanishing} to $d_{X}+d_{Y}$
to deduce that both functions vanish and hence that $\Omega$ is cyclic
for $(X_{G}\vee Y_{G})'\vee Y_{G}$. For $r=1$, the logarithmic bound
alone gives $f(d_{X}+d_{Y})=0$ by Lemma~\ref{lem:strict}, so the
argument does not imply that $d_{X}$ and $d_{Y}$ vanish, and so
no cyclicity can be deduced. Indeed, Nicoara and Popa \cite[Theorem 1.1]{NP}
showed that for $G=\mathbb{Z}$ equality of the base entropies suffices
for conjugacy even when the ratio groups differ.

\subsection{Extension of the conjugacy}\label{sec:lift}

Let $G$ be any countably infinite group. As shown by Popa \cite[Section 2.2.0]{Popa},
after amplification the inclusion $R_{D}\subset\mathcal{M}_{D}$ is
a crossed product inclusion for a trace-scaling action of $\Lambda_{D}$.
If $\Lambda_{D}=\Lambda_{E}$ and \eqref{eq:matched} holds for every
$\lambda\in\Lambda_{D}$, the amplification of $\theta$ intertwines
the two trace-scaling actions modulo inner automorphisms. By Sutherland’s
criterion for equivalence of extensions \cite[Proposition 5.1.2]{Sutherland},
the remaining obstruction to extending $\theta$ is the cohomology
class of a scalar $2$-cocycle on the ratio group.

We give a direct proof using the modular eigenspaces. The key point
is that asymptotic abelianness of the Bernoulli shifts forces the
cocycle to be symmetric and hence a coboundary.
\begin{prop}
\label{prop:lift} Let $G$ be countably infinite and let $\theta:R_{D}\to R_{E}$
be a conjugacy of the Connes--Størmer shifts. Suppose $\Lambda_{D}=\Lambda_{E}$
and \eqref{eq:matched} has a solution for every $\lambda\in\Lambda_{D}$.
Then $\theta$ extends to a state-preserving normal isomorphism $T:\mathcal{M}_{D}\to\mathcal{M}_{E}$
as in Theorem~\ref{th:general}. 
\end{prop}

\begin{proof}
Write $\Lambda=\Lambda_{D}=\Lambda_{E}$. For each $\lambda\in\Lambda$,
choose $v,w$ as in \eqref{eq:matched}. There is an onto linear map
$T_{\lambda}:\mathcal{M}_{D}(\lambda)\to\mathcal{M}_{E}(\lambda)$
with 
\[
T_{\lambda}(avb)=\theta(a)w\theta(b)\quad(a,b\in R_{D}).
\]
Indeed, choose $a_{i}\in R_{D}$ by comparison in the finite factor
so that $\sum_{i}a_{i}qa_{i}^{*}=1$. Then 
\[
x=\sum_{i}a_{i}v(v^{*}a_{i}^{*}x),\qquad v^{*}a_{i}^{*}x\in R_{D}\quad(x\in\mathcal{M}_{D}(\lambda)).
\]
The same argument with $w$ in place of $v$ shows that every element
of $\mathcal{M}_{E}(\lambda)$ is a finite sum of terms $awb$ with
$a,b\in R_{E}$. Applying \eqref{eq:matched} to the isomorphism and
its inverse gives 
\begin{equation}
T_{\lambda}(x)^{*}T_{\lambda}(y)=\theta(x^{*}y),\qquad T_{\lambda}(x)T_{\lambda}(y)^{*}=\theta(xy^{*})\label{eq:inner}
\end{equation}
on finite sums, proving well-definedness. In particular the map gives
a solution of \eqref{eq:matched} for any nonzero partial isometry
of eigenvalue $\lambda$ in the source.

The map is unique up to phase among bimodule maps satisfying \eqref{eq:inner}.
If $w_{1},w_{2}$ are two images of $v$, their eigenvalues cancel
and \eqref{eq:matched} gives 
\[
w_{1}^{*}w_{2}\in\theta(pR_{D}p)'\cap\theta(p)R_{E}\theta(p)=\mathbb{C}\theta(p).
\]
The two partial isometries have the same supports, so the scalar has
modulus one.

Take $T_{1}=\theta$. Products of elements of eigenvalues $\lambda,\mu$
span the $\lambda\mu$-space by the finite decomposition above, now
with $v^{*}a_{i}^{*}x$ of eigenvalue $\mu$. On products the corresponding
assignment is 
\[
\sum_{i}x_{i}y_{i}\longmapsto\sum_{i}T_{\lambda}(x_{i})T_{\mu}(y_{i}).
\]
It respects \eqref{eq:inner} by applying the identities first to
the two middle factors. Uniqueness gives a scalar $a(\lambda,\mu)$
of modulus one such that 
\[
T_{\lambda}(x)T_{\mu}(y)=a(\lambda,\mu)T_{\lambda\mu}(xy).
\]
Associativity on nonzero products of matrix units at disjoint sites
gives 
\[
a(\lambda,\mu)a(\lambda\mu,\nu)=a(\mu,\nu)a(\lambda,\mu\nu),\qquad a(1,\lambda)=a(\lambda,1)=1.
\]
Thus $a$ is a normalized $2$-cocycle. Also $\alpha_{g}^{E}\circ T_{\lambda}\circ(\alpha_{g}^{D})^{-1}$
is a phase times $T_{\lambda}$ by uniqueness.

To prove symmetry, we compare a local eigenoperator with distant translates
of another. Write $\|z\|_{2}^{2}=\psi(z^{*}z)$ for the norm squared
in the corresponding product state. Take fixed nonzero local homogeneous
$x,y$ of respective eigenvalues $\lambda,\mu$. For $g$ outside
a finite subset of $G$ the elements $x,\alpha_{g}^{D}y$ commute
and their product has state $L^{2}$-norm $\|x\|_{2}\|y\|_{2}$. Hence
\[
\|[T_{\lambda}(x),T_{\mu}(\alpha_{g}^{D}y)]\|_{2}=|a(\lambda,\mu)-a(\mu,\lambda)|\,\|x\|_{2}\|y\|_{2}.
\]
The commutator tends to zero in this norm, since the second image
is a phase times a translate of a fixed eigenoperator. Approximate
both fixed eigenoperators by their expectations onto finite tensor
products. These expectations preserve the eigenvalues, and the local
approximants commute once their supports are disjoint. To control
the error from right multiplication by an eigenoperator $z$ of eigenvalue
$\gamma$, use 
\[
\|tz\|_{2}^{2}=\gamma^{-1}\psi_{E}(t^{*}tzz^{*})\le\gamma^{-1}\|z\|^{2}\|t\|_{2}^{2}.
\]
Here $zz^{*}$ is in the centralizer. It follows that $a(\lambda,\mu)=a(\mu,\lambda)$.

Since $\Lambda$ is a finitely generated subgroup of $\mathbb{R}_{>0}$,
it is free abelian. The extension of $\Lambda$ by $\mathbb{T}$ defined
by $a$ is abelian by symmetry. Lifting a basis of $\Lambda$ to this
extension gives a homomorphic section $\lambda\mapsto(\lambda,c_{\lambda})$.
Thus
\[
c_{\lambda\mu}=a(\lambda,\mu)c_{\lambda}c_{\mu},\qquad c_{1}=1.
\]
Replacing $T_{\lambda}$ by $c_{\lambda}T_{\lambda}$ makes the maps
multiplicative. They now preserve adjoints, since 
\[
T_{\lambda^{-1}}(x^{*})T_{\lambda}(y)=\theta(x^{*}y)=T_{\lambda}(x)^{*}T_{\lambda}(y)
\]
for $x,y\in\mathcal{M}_{D}(\lambda)$, and the range projections of
the $\lambda$-space have join one. On finite spectral sums we obtain
a state-preserving $*$-isomorphism. Its GNS unitary intertwines left
multiplication and gives a normal isomorphism $T:\mathcal{M}_{D}\to\mathcal{M}_{E}$.

Write the remaining phases as 
\[
\alpha_{g}^{E}\circ T_{\lambda}\circ(\alpha_{g}^{D})^{-1}=\chi_{g}(\lambda)T_{\lambda}.
\]
Multiplicativity makes each $\chi_{g}$ a character of $\Lambda$.
The group law gives $\chi_{gh}=\chi_{g}\chi_{h}$.

Let $\delta$ denote the state-preserving automorphism $\bigotimes_{h\in G}\gamma_{\chi_{h}}^{E}$
of $\mathcal{M}_{E}$. Since $\chi_{g^{-1}h}=\chi_{g}^{-1}\chi_{h}$,
we have 
\[
\alpha_{g}^{E}\circ\delta\circ T=\delta\circ(\beta_{\chi_{g}}^{E})^{-1}\circ\alpha_{g}^{E}\circ T=\delta\circ T\circ\alpha_{g}^{D}.
\]
Thus $\delta\circ T$ conjugates the full tensor product actions.
The correction $\delta$ need not fix $R_{E}$ pointwise. 
\end{proof}
For $G=\mathbb{F}_{r}$ with $2\le r<\infty$, the proof of Theorem~\ref{th:ratios}
gives a solution of \eqref{eq:matched} for each $\lambda\in\Lambda_{D}$.
Proposition~\ref{prop:lift} therefore completes the proof of Theorem~\ref{th:general}
in the free group case.

\section{The passage to nonamenable groups}\label{sec:general}

Let $G$ be countable and nonamenable, and let $\theta:R_{D}\to R_{E}$
be a conjugacy. We retain the coupling \eqref{eq:omega}.

By the theorem of Gaboriau and Lyons \cite[Theorem 1]{GL}, $\Gamma=\mathbb{F}_{2}$
admits a random embedding into $G$ in the sense of Monod \cite[Definitions 5.1 and 5.2]{Monod}.
In our convention this means that there is a random injective map
$\iota:\Gamma\to G$ with $\iota(e)=e$ whose law is unchanged when
we move the root from $e$ to any $s\in\Gamma$. More precisely, writing
$C_{\iota}=\iota(\Gamma)$, we have
\begin{equation}
\iota_{s}(t)=\iota(s)^{-1}\iota(st),\qquad\iota_{s}\overset{\mathrm{law}}{=}\iota,\qquad C_{\iota_{s}}=\iota(s)^{-1}C_{\iota}.\label{eq:reroot}
\end{equation}

Indeed, Gaboriau and Lyons construct an essentially free probability-preserving
action of $\Gamma$ whose orbits lie in the orbits of the Bernoulli
shift of $G$. At a random point $x$ define $\iota(s)$ by $s^{-1}x=\iota(s)^{-1}x$.
Freeness gives uniqueness and injectivity almost surely. The map obtained
at $s^{-1}x$ is precisely $\iota_{s}$, so invariance of the measure
gives \eqref{eq:reroot}. If $\Gamma$ is a subgroup of $G$, we may
take $\iota$ to be the inclusion and omit all averages.

To see how the random embedding enters the proof of Theorem~\ref{th:general},
suppose that the ratio groups differ. Interchanging $D$ and $E$
if necessary, choose $\lambda\in\Lambda_{D}\setminus\Lambda_{E}$
and a local matrix unit $x$ of eigenvalue $\lambda$. Since $\mathcal{M}_{E}(\lambda)=\{0\}$,
Lemma~\ref{lem:corner} implies that
\[
\Pi_{G\setminus K}X(x)\Omega=0\qquad\text{for every finite }K\subset G.
\]
From this vanishing we will construct probability measures on the
randomly embedded copy $C_{\iota}$ of $\mathbb{F}_{2}$. Identifying
each $\iota(t)$ with $t$ and averaging over $\iota$ will give almost
invariant probability measures on $\mathbb{F}_{2}$ (Proposition~\ref{prop:almost-invariant}),
contradicting its nonamenability. The argument rules out such vanishing
for every nonzero local matrix unit and thus also gives the partial
isometries needed to extend $\theta$.

We shall apply the free group argument to the image of $\iota$ and
to successive enlargements of this image. Let $F=(f_{1},\ldots,f_{l})$
be a finite list of distinct elements of $G$ with $f_{1}=e$. To
partition $\mathcal{V}=C_{\iota}F$, assign each point to the first
translate $C_{\iota}f_{j}$ containing it. Thus
\[
\mathcal{V}_{s}(\iota)=\left\{ \iota(s)f_{j}:\iota(s)f_{j}\notin\bigcup_{k<j}C_{\iota}f_{k}\right\} ,\qquad\mathcal{V}(U)=\bigcup_{s\in U}\mathcal{V}_{s}(\iota).
\]
Injectivity gives $\mathcal{V}=\bigsqcup_{s\in\Gamma}\mathcal{V}_{s}(\iota)$.
Each $\mathcal{V}_{s}(\iota)$ contains $\iota(s)$, so $1\le|\mathcal{V}_{s}(\iota)|\le l$.
By \eqref{eq:reroot},
\[
\mathcal{V}_{st}(\iota)=\iota(s)\mathcal{V}_{t}(\iota_{s}).
\]
Writing $\mathbb{E}$ for expectation over $\iota$, we obtain $\mathbb{E}|\mathcal{V}(U)|=m|U|$
for every finite $U\subset\Gamma$, where $m=\mathbb{E}|\mathcal{V}_{e}|$.

\subsection{The entropy comparison on the enlarged image}

The blocks $\mathcal{V}_{s}(\iota)$ depend on the random embedding.
We therefore need a version of Theorem~\ref{th:cond} in which translation
invariance is required only after averaging.
\begin{lem}
\label{lem:averaged} Let $(W_{s})_{s\in\Gamma}$ be a random family
of pairwise commuting matrix factors of matrix size at most $k$,
acting on a Hilbert space with a fixed unit vector. Let $P,Q$ be
random von Neumann algebras satisfying \eqref{eq:galois} almost surely
with $W=W_{\Gamma}$. For $N=P,Q$ and finite $U\subset\Gamma$, suppose
that $H(W_{U}\mid N)$ is measurable and put
\[
h_{N}(U)=\mathbb{E}H(W_{U}\mid N).
\]
If $h_{P}$ and $h_{Q}$ are invariant under left translation by $\Gamma$,
then $F_{n}(h_{P}+h_{Q})\geq0$ for every $n$. In particular, $f(h_{P})+f(h_{Q})\geq0$.
\end{lem}

\begin{proof}
The functions $h_{N}$ are submodular by averaging. For disjoint finite
$U,V$, Lemma~\ref{lem:cond-sites} gives
\[
\mathbb{E}I_{N}(U:V)=h_{N}(U)+h_{N}(V)-h_{N}(U\cup V).
\]
Thus $\mathbb{E}I_{N}(U:V)$ is invariant under simultaneous left
translation of $U$ and $V$. For an infinite set $E\subseteq\Gamma\setminus U$
the same assertion follows by monotone convergence, since $I_{N}(U:V)$
increases to $I_{N}(U:E)$ as $V\uparrow E$ and is bounded by $2|U|\log k$.

The relations \eqref{eq:mass} and \eqref{eq:weak} hold pointwise,
since their proofs use no translation invariance. Taking expectations
gives the same relations for $\mathbb{E}I_{P}$, $\mathbb{E}I_{Q}$
and $j=h_{P}+h_{Q}$. The chain rule also passes to expectations.
The rest of the proof of Theorem~\ref{th:cond} now applies with
$m_{U}(t)=\mathbb{E}I_{P}(U:\Gamma_{<t}\setminus U)$.
\end{proof}
We now take the same blocks on both sides of the coupling and put
\[
W_{s}=X_{\mathcal{V}_{s}}\vee Y_{\mathcal{V}_{s}},\qquad W=X_{\mathcal{V}}\vee Y_{\mathcal{V}},\qquad Q=(X_{G}\vee Y_{\mathcal{V}})',\qquad P=(Q\vee W)'.
\]
The reason for using all of $X_{G}$ in the definition of $Q$ is
the pair of inclusions 
\begin{equation}
X_{G\setminus\mathcal{V}}\subset P\subset Y_{G}',\qquad Y_{G\setminus\mathcal{V}}\subset Q\subset X_{G}'.\label{eq:exterior}
\end{equation}
Indeed the second follows from the definition, and it gives the first.
Now $P\vee W$ contains $X_{G}\vee Y_{\mathcal{V}}$ and commutes
with $Q$, so $Q=(P\vee W)'$.
\begin{prop}
\label{prop:enlarge} For each fixed $F$ we have $\overline{(Q\vee Y_{\mathcal{V}})\Omega}=\mathcal{H}$
almost surely. 
\end{prop}

\begin{proof}
We repeat the entropy comparison of Proposition~\ref{prop:cyclic},
grouping the sites into blocks and applying $f$ only after averaging.
Recall that $m=\mathbb{E}|\mathcal{V}_{e}|$ is the expected number
of sites in the block at the root. By \eqref{eq:reroot}, $\mathbb{E}|\mathcal{V}_{s}|=m$
for every $s\in\Gamma$. Since both marginals are product states,
the entropies of a block of $k$ sites are $kH_{D}$ and $kH_{E}$,
respectively. Averaging over $\iota$ gives the entries $mH_{D}$
and $mH_{E}$ in the table below.
\[
\begin{array}{lcc}
 & \text{Single sites} & \text{Random blocks}\\
\text{Index group} & \mathbb{F}_{r} & \Gamma=\mathbb{F}_{2}\\
\text{Algebras at }s & X_{\{s\}},\,Y_{\{s\}} & X_{\mathcal{V}_{s}},\,Y_{\mathcal{V}_{s}}\\
\text{Mean marginal entropies} & H_{D},\,H_{E} & mH_{D},\,mH_{E}\\
\text{Error terms} & d_{X},\,d_{Y} & a_{X},\,a_{Y}
\end{array}
\]
We define $a_{X}$ and $a_{Y}$ below. For the random blocks above,
the functions in Lemma~\ref{lem:averaged} are
\[
h_{N}(U)=\mathbb{E}H(X_{\mathcal{V}(U)}\vee Y_{\mathcal{V}(U)}\mid N)\qquad(N=P,Q).
\]
Replacing $U$ by $sU$ amounts to using $\iota_{s}$ in place of
$\iota$ and translating all sites by $\iota(s)$. The translation
preserves the coupling, and $\iota_{s}$ has the same law as $\iota$
by \eqref{eq:reroot}. Thus both functions are invariant under left
translation by $\Gamma$. Since $|\mathcal{V}_{s}|\leq l$, each $W_{s}$
has matrix size at most $(db)^{l}$. Measurability is verified below.
Lemma~\ref{lem:averaged} therefore gives $f(h_{P})+f(h_{Q})\geq0$.

For a finite set $U\subset\Gamma$ put
\begin{align*}
a_{X}(U) & =\mathbb{E}\big[|\mathcal{V}(U)|H_{D}+H(X_{\mathcal{V}(U)}\mid Q\vee Y_{\mathcal{V}})\big],\\
a_{Y}(U) & =\mathbb{E}\big[|\mathcal{V}(U)|H_{E}+H(Y_{\mathcal{V}(U)}\mid P\vee X_{\mathcal{V}})\big].
\end{align*}
For each $\iota$, the inclusions \eqref{eq:exterior} imply
\[
Y_{G}\subset Q\vee Y_{\mathcal{V}}\subset X_{G}',\qquad X_{G}\subset P\vee X_{\mathcal{V}}\subset Y_{G}'.
\]
Hence both integrands are nonnegative by duality. Lemma~\ref{lem:local}
and $|\mathcal{V}(U)|\le l|U|$ give
\[
0\le a_{X}(U)+a_{Y}(U)\le(d+b)\log(1+l|U|).
\]
Since $l$ is fixed, taking $U=B_{n}\subset\Gamma$ gives $(a_{X}+a_{Y})(B_{n})=o(|B_{n}|)$,
as required in Corollary~\ref{cor:vanishing}.

To estimate $f(h_{Q})$, apply Proposition~\ref{prop:exchange} to
$(U,V)\mapsto\mathbb{E}H(X_{\mathcal{V}(U)}\vee Y_{\mathcal{V}(V)}\mid Q)$,
taking the limit as $V\uparrow\Gamma$ first. For either choice of
conditioning algebra, the conditional entropy of the left block is
bounded in absolute value by $l|U|\log d$, and that of the right
block by $l|V|\log b$. Thus for each fixed block we can pass to the
limit in the other variable under the integral. In particular, the
chain rule and Lemma~\ref{lem:cond-chain} give
\[
\lim_{V\uparrow\Gamma}\mathbb{E}H(X_{\mathcal{V}(U)}\mid Q\vee Y_{\mathcal{V}(V)})=-m|U|H_{D}+a_{X}(U).
\]
Thus $a_{X}$ is invariant and submodular. To estimate $f(h_{P})$,
apply the same proposition to $(U,V)\mapsto\mathbb{E}H(X_{\mathcal{V}(U)}\vee Y_{\mathcal{V}(V)}\mid P)$,
taking the limit as $U\uparrow\Gamma$ first. This gives the same
conclusion for $a_{Y}$. As in \eqref{eq:upper}, the marginal terms
are bounded by the corresponding one-site entropies, giving
\begin{align*}
f(h_{Q}) & \le m(H_{E}-H_{D})+f(a_{X}),\\
f(h_{P}) & \le m(H_{D}-H_{E})+f(a_{Y}).
\end{align*}
It follows that $0\le f(h_{P})+f(h_{Q})\le f(a_{X}+a_{Y})$. Corollary~\ref{cor:vanishing}
gives $a_{X}=a_{Y}=0$.

For cyclicity we need only the block at the root. Since the expectation
is zero, the nonnegative integrand defining $a_{X}(\{e\})$ vanishes
almost surely. Fix such a map $\iota$ and put $N=Q\vee Y_{\mathcal{V}}$.
Let $p$ project onto $\overline{N\Omega}$. We have
\[
H(X_{\mathcal{V}_{e}}\mid N)=-|\mathcal{V}_{e}|H_{D}=-H(\omega_{X_{\mathcal{V}_{e}}}).
\]
The support calculation in Proposition~\ref{prop:cyclic} gives $p\in X_{\mathcal{V}_{e}}'$.
In particular $p$ commutes with $X_{\{e\}}$, since $e\in\mathcal{V}_{e}$.

To reach sites outside $\mathcal{V}$, let $u\in R_{D}$ implement
a finite permutation of $G$. By \eqref{eq:mirror} and $Y_{G}\subset N\subset X_{G}'$,
\[
U=X(u)Y(\theta(u)^{*}),\qquad U\Omega=\Omega,\qquad UNU^{*}=N.
\]
Hence $UpU^{*}=p$. Conjugating $X_{\{e\}}$ by these unitaries shows
that $p$ commutes with every left site. It also commutes with $Y_{G}\subset N$.
Joint cyclicity now gives $p=1$.
\end{proof}
We verify that the conditional entropies averaged above are measurable
functions of $\iota$. Membership in each of the site sets is a Borel
condition, so the corresponding algebras have countably many generators
$T_{j}(\iota)$ depending measurably on $\iota$. For the commutant,
consider its unit ball
\[
\mathcal{K}_{\iota}=\{x\in\mathcal{B}(\mathcal{H}):\|x\|\leq1,\ [x,T_{j}(\iota)]=[x,T_{j}(\iota)^{*}]=0\text{ for all }j\}.
\]
The commutation relations are Borel in $(\iota,x)$ and weak-operator
continuous in $x$. Thus each $\mathcal{K}_{\iota}$ is compact in
the weak operator topology. Fix a countable basis $(U_{n})$ for this
topology on the ambient unit ball, which is compact metrizable since
$\mathcal{H}$ is separable. By the Arsenin--Kunugui theorem \cite[Theorem 18.18]{Kechris}
we can choose a Borel map $\iota\mapsto x_{n}(\iota)$ with $x_{n}(\iota)\in U_{n}\cap\mathcal{K}_{\iota}$
whenever this intersection is nonempty and $x_{n}(\iota)=0$ otherwise.
For every $\iota$, these operators are weak-operator dense in $\mathcal{K}_{\iota}$.
Adding all rational convex combinations gives strong-star density,
since the weak operator and strong-star closures of a convex set agree.
For a join we combine the lists of generators and apply this construction
twice to obtain the double commutant.

Consider now any of the conditional entropies $H(\mathfrak{A}\mid N)$
above. The finite matrix algebra $\mathfrak{A}$ takes only countably
many values, so we can work on each Borel set where $\mathfrak{A}$
is fixed. Choose matrix units $(e_{ij})$ in $\mathfrak{A}$. In Kosaki’s
variational formula \cite{Kosaki} for $I(\mathfrak{A}:N)$ we may
use step functions with rational points of discontinuity and values
$\sum_{i,j}e_{ij}x_{ij}$, where each $x_{ij}$ is an integer multiple
of one of the operators in the strong-star dense sequence for the
unit ball of $N$. Indeed, the quadratic expressions in the formula
are strong-star continuous on bounded sets. Each such test gives a
measurable function of $\iota$, since the joint state is a vector
state and
\[
(\omega_{\mathfrak{A}}\otimes\omega_{N})\Big(\sum_{i,j}e_{ij}\otimes x_{ij}\Big)=\sum_{i,j}\omega(e_{ij})\omega(x_{ij}).
\]
Thus $I(\mathfrak{A}:N)$ is a countable supremum of measurable functions,
and $H(\mathfrak{A}\mid N)=H(\omega_{\mathfrak{A}})-I(\mathfrak{A}:N)$
is measurable.

In the free group case we obtained the strong convergence \eqref{eq:tails}.
For Lemma~\ref{lem:corner} it suffices to show that for each nonzero
local matrix unit $x$ there is a finite set $K=K(x)\subset G$ such
that
\[
\Pi_{G\setminus K}X(x)\Omega\ne0.
\]
We will deduce this from Proposition~\ref{prop:enlarge} and the
nonamenability of $\Gamma$.

\subsection{Compatible projections}

Enumerate $G=\{f_{1}=e,f_{2},\ldots\}$ and set $K_{n}=\{f_{1},\ldots,f_{n}\}$,
$\mathcal{V}^{(n)}(\iota)=C_{\iota}K_{n}$. Thus $K_{n}\subset\mathcal{V}^{(n)}(\iota)\uparrow G$.
By countability, we may work on a conull set of maps, stable under
changes of root, on which Proposition~\ref{prop:enlarge} holds for
all $K_{n}$. Lemma~\ref{lem:standard} gives a standard representation
on each $\mathcal{V}^{(n)}(\iota)$ with multiplicity. We need to
compare these representations without assuming that they come from
a product representation over $G$.
\begin{lem}
\label{lem:compatible} For each $y\in G$, the projection onto the
state vector at $y$ in the representation of Lemma~\ref{lem:standard}
on $\mathcal{V}^{(n)}(\iota)$ is the same for all $n$ such that
$y\in\mathcal{V}^{(n)}(\iota)$. Denote it by $\Pi_{y}^{\iota}$.
These projections commute and depend measurably on $\iota$. For every
finite $K\subset G$,
\[
[\Pi_{y}^{\iota},X(\theta^{-1}(a))]=[\Pi_{y}^{\iota},Y(a)]=0\qquad(a\in R_{E}(K),\ y\notin K).
\]
Moreover, for $s\in\Gamma$ and $g=\iota(s)$,
\begin{equation}
U_{g^{-1}}\Pi_{y}^{\iota}U_{g^{-1}}^{*}=\Pi_{g^{-1}y}^{\iota_{s}}.\label{eq:cov}
\end{equation}
\end{lem}

\begin{proof}
In each of the indicated representations the projection at $y$ is
given by
\[
\Pi_{y}^{\iota}=\bigvee_{K\subset G\text{ finite}}\Pi_{\{y\}\cup(C_{\iota}\setminus K)}.
\]
Indeed, $C_{\iota}\subset\mathcal{V}^{(n)}(\iota)$ for every $n$.
By Lemma~\ref{lem:standard}, the projections on the right increase
with $K$ and act as the projection onto the state vector at each
site in $\{y\}\cup(C_{\iota}\setminus K)$ and as the identity elsewhere.
On a tensor basis vector of finite support they therefore agree with
the projection at $y$ as soon as $K$ contains the support. This
proves the formula and hence independence of $n$.

Any finite collection of sites lies in a single $\mathcal{V}^{(n)}(\iota)$,
where the corresponding projections act on separate tensor factors.
This proves commutativity. Taking $\mathcal{V}^{(n)}(\iota)$ to contain
$K\cup\{y\}$ gives the asserted commutation relations with the two
actions of $R_{E}(K)$.

Taking $K=K_{m}$ gives $\Pi_{y}^{\iota}$ as an increasing strong
limit of measurable projections, since \eqref{eq:central} can be
tested on countable dense families of local centralizer unitaries.
Finally, $C_{\iota_{s}}=g^{-1}C_{\iota}$ by \eqref{eq:reroot}. Conjugating
the supremum by $U_{g^{-1}}$ and replacing $K$ by $g^{-1}K$ gives
\eqref{eq:cov}.
\end{proof}
For a unit vector $\xi\in\mathcal{H}$ let $\mu_{\iota,\xi}$ be the
joint spectral law of the projections $\Pi_{y}^{\iota}$ in the vector
state of $\xi$. We regard it as a probability measure on subsets
$\mathcal{S}\subset G$, with $y\in\mathcal{S}$ when the value of
$\Pi_{y}^{\iota}$ is zero.
\begin{lem}
\label{lem:spectral-support} For every unit vector $\xi\in\mathcal{H}$,
\begin{equation}
|\mathcal{S}\cap\mathcal{V}^{(n)}(\iota)|<\infty\quad\text{for all }n,\quad\mu_{\iota,\xi}\text{-almost surely}.\label{eq:finitestrips}
\end{equation}
If $\Pi_{G\setminus K}\xi=0$ for every finite $K\subset G$, then
$\mathcal{S}$ is infinite $\mu_{\iota,\xi}$-almost surely.
\end{lem}

\begin{proof}
Fix $n$. In the representation on $\mathcal{V}^{(n)}(\iota)$, each
tensor basis vector is fixed by all but finitely many of the projections
$\Pi_{y}^{\iota}$ with $y\in\mathcal{V}^{(n)}(\iota)$. Thus the
spectral projection of the event $|\mathcal{S}\cap\mathcal{V}^{(n)}(\iota)|<\infty$
is the identity. Intersecting these countably many events gives \eqref{eq:finitestrips}.

For every finite $K\subset G$ we have
\[
\bigwedge_{y\notin K}\Pi_{y}^{\iota}\le\Pi_{G\setminus K}.
\]
Indeed, let $U\subset G\setminus K$ be finite and choose $n$ with
$U\subset\mathcal{V}^{(n)}(\iota)$. Every vector in the range of
the meet has the state vector at all sites in $U$, so it satisfies
\eqref{eq:central} for $a\in R_{E}(U)$. Exhausting $G\setminus K$
by such sets $U$ gives the inequality. Under the vanishing hypothesis,
\[
\mu_{\iota,\xi}(\mathcal{S}\subseteq K)=\left\Vert \left(\bigwedge_{y\notin K}\Pi_{y}^{\iota}\right)\xi\right\Vert ^{2}\le\|\Pi_{G\setminus K}\xi\|^{2}=0.
\]
There are only countably many finite subsets $K$ of $G$.
\end{proof}

\subsection{Almost invariant probabilities}

Fix a nonzero local matrix unit $x$ and put
\[
\xi=\frac{X(x)\Omega}{\|X(x)\Omega\|}.
\]
Write $\mu_{\iota,\xi}^{(n)}$ for the restriction of the joint law
to the coordinates outside $K_{n}$.
\begin{lem}
\label{lem:tail-variation} For each $h\in G$,
\[
\|\mu_{\iota,U_{h}\xi}^{(n)}-\mu_{\iota,\xi}^{(n)}\|_{\mathrm{var}}\longrightarrow0\qquad\text{uniformly in }\iota.
\]
\end{lem}

\begin{proof}
Extend the partial bijection $t\mapsto ht$ on the support of $x$
to a finite permutation of $G$. Its implementing unitary $u\in R_{D}$
satisfies $\alpha_{h}^{D}(x)=uxu^{*}$, so \eqref{eq:mirror} gives
\[
U_{h}\xi=X(u)Y(\theta(u)^{*})\xi.
\]
Choose unitaries $a_{n}\in R_{E}(K_{n})$ converging strongly-star
to $\theta(u)$ by approximating a bounded self-adjoint logarithm
with product expectations and exponentiating. Put
\[
T_{n}=X(\theta^{-1}(a_{n}))Y(a_{n}^{*}).
\]
Then $T_{n}\xi\to U_{h}\xi$. By Lemma~\ref{lem:compatible}, $T_{n}$
commutes with $\Pi_{y}^{\iota}$ for all $y\notin K_{n}$. Hence $\mu_{\iota,T_{n}\xi}^{(n)}=\mu_{\iota,\xi}^{(n)}$,
and
\[
\|\mu_{\iota,U_{h}\xi}^{(n)}-\mu_{\iota,\xi}^{(n)}\|_{\mathrm{var}}\le2\|U_{h}\xi-T_{n}\xi\|\longrightarrow0.
\]
The bound is independent of $\iota$.
\end{proof}
\begin{prop}
\label{prop:almost-invariant} Suppose that for some nonzero local
matrix unit $x$ we have
\[
\Pi_{G\setminus K}X(x)\Omega=0\qquad\text{for every finite }K\subset G.
\]
Then there are probability measures $\nu_{n}$ on $\Gamma=\mathbb{F}_{2}$
such that
\[
\|(s^{-1})_{*}\nu_{n}-\nu_{n}\|_{1}\longrightarrow0\qquad(s\in\Gamma).
\]
\end{prop}

\begin{proof}
By Lemma~\ref{lem:spectral-support}, $\mathcal{S}$ is almost surely
infinite under $\mu_{\iota,\xi}$ but meets each $\mathcal{V}^{(n)}(\iota)$
in only finitely many points. Since $\mathcal{V}^{(n)}(\iota)\uparrow G$,
for each $n$ we can choose the least $j>n$ such that
\[
\mathcal{S}\cap(\mathcal{V}^{(j)}(\iota)\setminus\mathcal{V}^{(j-1)}(\iota))\ne\varnothing.
\]
Each point of this finite intersection has the form $\iota(t)f_{j}$
for a unique $t\in\Gamma$. Let $k_{n}(\iota,\mathcal{S})$ be the
uniform probability measure on the set of these indices $t$. Set
$k_{n}=0$ if there is no such $j$ or the intersection is infinite.
This measurable rule uses only the coordinates of $\mathcal{S}$ outside
$\mathcal{V}^{(n)}(\iota)$.

Define probability measures on $\Gamma$ by
\[
\nu_{n,\iota}=\int k_{n}(\iota,\mathcal{S})\,d\mu_{\iota,\xi}(\mathcal{S}),\qquad\nu_{n}=\mathbb{E}\,\nu_{n,\iota}.
\]
Fix $s\in\Gamma$ and put $g=\iota(s)$. By \eqref{eq:reroot}, $\mathcal{V}^{(j)}(\iota_{s})=g^{-1}\mathcal{V}^{(j)}(\iota)$
for every $j$. Thus replacing $(\iota,\mathcal{S})$ by $(\iota_{s},g^{-1}\mathcal{S})$
leaves the least $j$ unchanged. Since $g^{-1}\iota(t)f_{j}=\iota_{s}(s^{-1}t)f_{j}$,
each selected index $t$ becomes $s^{-1}t$. Hence
\[
(s^{-1})_{*}k_{n}(\iota,\mathcal{S})=k_{n}(\iota_{s},g^{-1}\mathcal{S}).
\]

To see how the law of $\mathcal{S}$ changes, recall that $y\in\mathcal{S}$
corresponds to the projection $1-\Pi_{y}^{\iota}$. For every finite
$U\subset G$, \eqref{eq:cov} gives
\[
\left\Vert \prod_{y\in U}(1-\Pi_{y}^{\iota})\xi\right\Vert ^{2}=\left\Vert \prod_{y\in U}(1-\Pi_{g^{-1}y}^{\iota_{s}})U_{g^{-1}}\xi\right\Vert ^{2}.
\]
These are the probabilities of $U\subseteq\mathcal{S}$ under $\mu_{\iota,\xi}$
and of $g^{-1}U\subseteq\mathcal{S}$ under $\mu_{\iota_{s},U_{g^{-1}}\xi}$,
respectively. Since these probabilities determine the law, if $\mathcal{S}$
has law $\mu_{\iota,\xi}$, then $g^{-1}\mathcal{S}$ has law $\mu_{\iota_{s},U_{g^{-1}}\xi}$.
Integrating the identity for $k_{n}$ and setting $\mathcal{T}=g^{-1}\mathcal{S}$
gives
\[
\begin{aligned}(s^{-1})_{*}\nu_{n,\iota} & =\int k_{n}(\iota_{s},g^{-1}\mathcal{S})\,d\mu_{\iota,\xi}(\mathcal{S})\\
 & =\int k_{n}(\iota_{s},\mathcal{T})\,d\mu_{\iota_{s},U_{g^{-1}}\xi}(\mathcal{T}).
\end{aligned}
\]
The selection depends only on coordinates outside $V^{(n)}(\iota_{s})\supset K_{n}$
and contracts variation distance. For fixed $\iota$, the element
$g=\iota(s)$ does not depend on $n$, so Lemma~\ref{lem:tail-variation}
with $h=g^{-1}$ gives
\[
\|(s^{-1})_{*}\nu_{n,\iota}-\nu_{n,\iota_{s}}\|_{1}\longrightarrow0.
\]

Since $\iota_{s}$ and $\iota$ have the same law, dominated convergence
gives
\[
\|(s^{-1})_{*}\nu_{n}-\nu_{n}\|_{1}\le\mathbb{E}\,\|(s^{-1})_{*}\nu_{n,\iota}-\nu_{n,\iota_{s}}\|_{1}\longrightarrow0.
\]
\end{proof}
\textbf{Theorem~\ref{th:general}.}\emph{ Let $G$ be countable and
nonamenable. Let $\theta:R_{D}\to R_{E}$ be a conjugacy between $\sigma^{D}$
and $\sigma^{E}$. Then $\Lambda_{D}=\Lambda_{E}$. Moreover, there
exists a homomorphism $G\ni g\mapsto\chi_{g}\in\widehat{\Lambda_{E}}$
so that $\theta$ extends to a state-preserving normal isomorphism
$T:\mathcal{M}_{D}\to\mathcal{M}_{E}$ satisfying
\[
\alpha_{g}^{E}\circ T=\beta_{\chi_{g}}^{E}\circ T\circ\alpha_{g}^{D},\qquad g\in G.
\]
In particular, the full tensor product actions $\alpha^{D}$ and $\alpha^{E}$
are state-preservingly conjugate by $(\bigotimes_{h\in G}\gamma_{\chi_{h}}^{E})\circ T$.}
\begin{proof}
For every nonzero local matrix unit $x$ there is a finite $K\subset G$
such that $\Pi_{G\setminus K}X(x)\Omega\ne0$. Otherwise Proposition~\ref{prop:almost-invariant}
would give almost invariant probability measures on $\mathbb{F}_{2}$,
contradicting nonamenability.

For each $\lambda\in\Lambda_{D}$ apply Lemma~\ref{lem:corner} to
a local matrix unit of eigenvalue $\lambda$. We obtain a solution
of \eqref{eq:matched} and in particular a nonzero element of $\mathcal{M}_{E}(\lambda)$.
Thus $\Lambda_{D}\subseteq\Lambda_{E}$. Applying the same argument
to $\theta^{-1}$ gives equality. The solutions of \eqref{eq:matched}
now give the asserted extension and the conjugacy of the full tensor
product actions by Proposition~\ref{prop:lift}.
\end{proof}
The argument for Theorem~\ref{th:general} does not establish equality
of the base entropies. In the entropy comparison the terms $m(H_{E}-H_{D})$
and $m(H_{D}-H_{E})$ cancel. The remaining sublinear terms vanish
by Corollary~\ref{cor:vanishing}. We do not expect the conclusion
of Theorem~\ref{th:main} to hold for all countable nonamenable groups.
Preservation of the base entropy already fails for abelian base algebras.
Indeed, using the construction of OpenAI \cite{OpenAIKap}, Burton
\cite[Theorem 1.4 and Appendix A]{Burton} gives an example of a countable
non-sofic group for which the Bernoulli shifts with uniform bases
of cardinalities $n$ and $n^{2}$ are conjugate for some $n>1$.

\appendix

\section{Stationary couplings and Sauvageot--Thouvenot entropy}\label{sec:st}

In this appendix let $G=\mathbb{F}_{r}$, $1\le r<\infty$, with free
generating set $S$. Sauvageot and Thouvenot \cite{ST} defined the
entropy of an automorphism using stationary couplings with classical
dynamical systems. We follow the exposition of Neshveyev and Størmer
\cite[Section 5.1]{NS}. For $G=\mathbb{Z}$ we show that allowing
a noncommutative auxiliary algebra recovers $I_{\phi}(\alpha)$. The
standard pairing \eqref{eq:pair} then realizes the maximal information
rate. In higher rank the choice of couplings matters even for classical
processes.

\subsection{Classical and quantum auxiliary systems}

Let $\alpha:G\curvearrowright(M,\phi)$ be as in Section~\ref{sec:invariant}.
For a finite-dimensional unital $C^{*}$-algebra $B$, a stationary
coupling is a state $\lambda$ on $M\otimes_{\min}B^{\otimes G}$
invariant under the simultaneous actions and restricting to $\phi$
on $M$. The second marginal is allowed to vary. For finite $F\subset G$
let $B_{F}=\bigotimes_{g\in F}B$ and put 
\[
b_{\lambda}(F)=H(\lambda|_{B_{F}}),\qquad d_{\lambda}(F)=H_{\lambda}(B_{F}\mid M)=b_{\lambda}(F)-I_{\lambda}(M:B_{F}).
\]
Here the mutual information is 
\[
I_{\lambda}(M:B_{F})=D_{\mathrm{Ar}}\big(\lambda|_{M\otimes B_{F}}\Vert\phi\otimes\lambda|_{B_{F}}\big).
\]
The restriction is normal since $\lambda(\,\cdot\,\otimes y)\le\phi$
for $0\le y\le1$. The same argument on a dense set of vectors gives
normality of the left action in the joint GNS space. When $B$ is
abelian we denote the classical process by $X$ and write $X_{F}$
for its coordinates in $F$.

For $G=\mathbb{Z}$ let $J_{n}=\{0,\ldots,n-1\}$ and $h_{\lambda}(B)=\lim_{n}b_{\lambda}(J_{n})/n$.
For an invariant submodular function $a$ as in Section~\ref{sec:tree},
the increments of $a(J_{n})$ decrease. Since word balls have length
$2n+1$, 
\[
F_{n}(a)=a(J_{2n+2})-a(J_{2n+1}),\qquad f(a)=\lim_{n\to\infty}\frac{a(J_{n})}{n}.
\]
In particular $f$ preserves pointwise inequalities on the line.

To relate our notation to the original definition, take a stationary
coupling with a classical system $(Y,\mu,T)$ and a finite partition
$\xi=(P_{i})_{i\in K}$ of $Y$. Its translates give a process with
$B=\ell^{\infty}(K)$. Write $\lambda$ for the induced coupling,
$q_{i}=1_{\{X_{0}=i\}}$ and $p_{i}=\mu(P_{i})$. For $p_{i}>0$ let
$\phi_{i}(x)=p_{i}^{-1}\lambda(x\otimes q_{i})$. The expression in
the definition of Sauvageot and Thouvenot becomes 
\[
h_{\mu}(T,\xi)-H_{\mu}(\xi)+\sum_{i:p_{i}>0}p_{i}D_{\mathrm{Ar}}(\phi_{i}\Vert\phi)=h_{\lambda}(B)-d_{\lambda}(\{0\}).
\]
Conversely, every classical process arises from its coordinate partition.
Thus the definition and the information rate formula in Neshveyev
and Størmer \cite[Definition 5.1.1, Proposition 5.1.4 and (5.3)]{NS}
give 
\begin{equation}
h_{\mathrm{ST}}(\alpha,\phi)=\sup_{B,\lambda}\big\{ h_{\lambda}(B)-d_{\lambda}(\{0\})\big\}=\sup_{B,\lambda}\lim_{n\to\infty}\frac{I_{\lambda}(M:B_{J_{n}})}{n},\label{eq:st}
\end{equation}
where $B$ is abelian in both suprema. Equality in \eqref{eq:st}
is an assertion about the suprema. For example, let $X_{i}=Y$ at
every site, with $Y$ a fair bit independent of $M$. Then $h_{\lambda}(B)-d_{\lambda}(\{0\})=-\log2$,
while the information rate is zero.
\begin{thm}
\label{th:quantumST} Let $G=\mathbb{Z}$ and suppose the action admits
a generating channel $\Phi:A^{\otimes\mathbb{Z}}\to M$. Allow $B$
to range over all finite-dimensional unital $C^{*}$-algebras. Then
\[
I_{\phi}(\alpha)=\sup_{B,\lambda}\big\{ h_{\lambda}(B)-d_{\lambda}(\{0\})\big\}=\sup_{B,\lambda}\lim_{n\to\infty}\frac{I_{\lambda}(M:B_{J_{n}})}{n}.
\]
The last supremum is attained for $B=A^{\mathrm{op}}$ and the coupling
\begin{equation}
\lambda_{\Phi}(x\otimes y^{\mathrm{op}})=\langle\xi_{\phi},xJ\Phi(y)^{*}J\xi_{\phi}\rangle.\label{eq:canonical}
\end{equation}
Here $J$ and $\xi_{\phi}$ are as in \eqref{eq:pair}. On a factor
the unrestricted supremum is $2f_{\mathrm{lr}}(\alpha,\phi)$. 
\end{thm}

\begin{proof}
\emph{Conditioning on the left.} Write $\mathcal{A}=A^{\otimes\mathbb{Z}}$
and let $\widehat{\Phi}:\mathcal{A}^{**}\to M$ be the normal extension
of $\Phi$. By the argument following Definition~\ref{def:channel},
$\widehat{\Phi}$ has a normal u.c.p. right inverse.

Let $L(U,F)$ be the entropy of the state on $A_{U}\otimes B_{F}$
obtained by composing $\lambda$ with $\Phi_{U}\otimes\mathrm{id}$.
Put $\rho=(\lambda|_{M\otimes B_{F}})\circ(\widehat{\Phi}\otimes\mathrm{id})$.
Data processing in both directions gives 
\[
I_{\lambda}(M:B_{F})=I_{\rho}(\mathcal{A}^{**}:B_{F})=\lim_{U\uparrow\mathbb{Z}}I_{\rho}(A_{U}:B_{F}).
\]
The last equality follows by continuity from below, since the local
algebras generate the bidual as a von Neumann algebra. Hence 
\begin{equation}
d_{\lambda}(F)=\lim_{U\uparrow\mathbb{Z}}\big(L(U,F)-h_{\Phi}(U)\big).\label{eq:fixedblock}
\end{equation}

In particular $|d_{\lambda}(F)|\le b_{\lambda}(F)$ by the finite-dimensional
bound.

\emph{Conditioning on the right.} We claim 
\[
c(U)=\lim_{F\uparrow\mathbb{Z}}\big(L(U,F)-b_{\lambda}(F)\big)\ge c_{\Phi}(U).
\]
In the GNS representation $(\pi,\mathcal{H}_{\lambda},\Omega)$ of
$\lambda$, use the isometry $V:L^{2}(M,\phi)\to\mathcal{H}_{\lambda}$
given by 
\[
V(x\xi_{\phi})=\pi(x\otimes1)\Omega,\qquad\Psi(y)=V^{*}\pi(1\otimes y)V\in M'\quad(y\in B_{F}).
\]
Indeed $V$ intertwines the left actions, so $\Psi$ takes values
in $M'$. The channel $v:B_{F}^{\mathrm{op}}\to M$, $v(y^{\mathrm{op}})=J\Psi(y)^{*}J$,
satisfies 
\[
\omega_{\Phi_{U},v}(x\otimes y)=\langle\xi_{\phi},\Phi_{U}(x)\Psi(y)\xi_{\phi}\rangle=\lambda(\Phi_{U}(x)\otimes y).
\]
Thus $L(U,F)-b_{\lambda}(F)\ge c_{\Phi}(U)$ for every $F$, proving
the claim.

The function $L$ is invariant and submodular. All interval rates
below are finite by the dimension bounds on the finite alphabets.
Proposition~\ref{prop:exchange} and \eqref{eq:fixedblock} yield
\begin{align*}
\lim_{n\to\infty}\frac{I_{\lambda}(M:B_{J_{n}})}{n} & =f(b_{\lambda})-f(d_{\lambda})\\
 & =f(h_{\Phi})-f(c)\le f(h_{\Phi})-f(c_{\Phi})=I_{\phi}(\alpha).
\end{align*}
For $\lambda_{\Phi}$, Lemma~\ref{lem:cond} gives $c=c_{\Phi}$.

\emph{Passing from blocks to one site.} The blocking argument in \cite[Proposition 5.1.4]{NS}
also works for a noncommutative $B$. Subadditivity of $d_{\lambda}$
bounds the first expression in \eqref{eq:st} by the information rate.
Conversely, fix $n$ and let $\widetilde{B}=\mathbb{C}\oplus B^{\otimes n}$.
For each offset $j\in J_{n}$ place a block at each site in $j+n\mathbb{Z}$
and a blank elsewhere. The corresponding homomorphism $\rho_{j}:\widetilde{B}^{\otimes\mathbb{Z}}\to B^{\otimes\mathbb{Z}}$
acts at site $i$ by 
\[
(z,b)_{i}\longmapsto\begin{cases}
b\text{ on the sites }i+J_{n}, & i\in j+n\mathbb{Z},\\
z1, & i\notin j+n\mathbb{Z}.
\end{cases}
\]
Averaging $\lambda\circ(\mathrm{id}\otimes\rho_{j})$ over $j$ gives
a stationary coupling $\widetilde{\lambda}$. The central summands
determine the offset on every interval of length at least $n$. For
each offset an interval of length $k$ records $k+O(n)$ consecutive
original sites. Since the $M$-marginal is the same for every offset,
the direct sum formula gives 
\[
h_{\widetilde{\lambda}}(\widetilde{B})=h_{\lambda}(B),\qquad H_{\widetilde{\lambda}}(\widetilde{B}_{\{0\}}\mid M)=H\big((1/n,1-1/n)\big)+\frac{1}{n}d_{\lambda}(J_{n}).
\]
Letting $n$ tend to infinity proves the equality of the suprema. 
\end{proof}
For classical $B$ write $p_{w}$ for the word probabilities on $F$
and $\rho_{U,w}$ for the conditional states on $A_{U}$ when $p_{w}>0$.
Then 
\[
L(U,F)-b_{\lambda}(F)=\sum_{w:p_{w}>0}p_{w}H(\rho_{U,w})\ge0.
\]
It follows that $c\ge0$, so $h_{\mathrm{ST}}(\alpha,\phi)\le f(h_{\Phi})$
on the line. For both the matrix product and its centralizer the canonical
generating channel gives $f(h_{\Phi})=H_{D}$. The product diagonal
realizes $H_{D}$ in \eqref{eq:st}. Sauvageot and Thouvenot \cite[Proposition 4.1]{ST}
proved agreement with the entropy of Connes, Narnhofer and Thirring
\cite{CNT} for nuclear $C^{*}$-algebras. As Neshveyev and Størmer
observe in \cite[p. 422]{NSI}, the same argument applies to injective
von Neumann algebras with a normal invariant state. Both algebras
here are injective, so in these two examples 
\[
h_{\mathrm{CNT}}=h_{\mathrm{ST}}=f_{\mathrm{lr}}=H_{D}.
\]

\subsection{The conditional term and module dimension}

Return to $G=\mathbb{F}_{r}$. For a classical process $X$ write
$f(X)=f(b_{\lambda})$. An unrestricted supremum of $f(X)-f(d_{\lambda})$
is already infinite for the fair binary Bernoulli shift when $r\ge2$.
Indeed, the Ornstein--Weiss map \cite{OW} sends independent fair
bits $x_{g}$ to 
\[
X_{g}=(x_{g}+x_{gs})_{s\in S}\pmod 2.
\]
The edge differences are independent fair bits since every finite
set of edges forms a forest. Iterating on each output coordinate produces
$r^{k}$ independent bits per site. This also gives couplings for
the tracial $M_{2}(\mathbb{C})$ shift on the factor $R$. Let the
bits be the coordinate projections of the product diagonal $A\subset R$,
acting on the right of $L^{2}(R)$, with vector $\widehat{1}$. The
left copy of $A$ determines the labels exactly. Thus at the $k$-th
iteration, 
\[
d_{\lambda}(F)=0,\qquad f(X)=r^{k}\log2.
\]
For $k\ge1$ the labels are invariant under the simultaneous flip
of all input bits. Their algebra is therefore properly contained in
$A^{\mathrm{op}}$, even though the left module has dimension one.

Let $R$ be a finite factor with normalized trace $\tau$ and a trace-preserving
action of $G$. In the joint cyclic representation of a stationary
coupling with $X$, write $C_{F}$ for the algebra generated by $X_{F}$,
and put 
\[
C=\bigvee_{F\text{ finite}}C_{F},\qquad N=R'\subset\mathcal{B}(\mathcal{H}_{\lambda}),\qquad t=\dim_{R}\mathcal{H}_{\lambda}.
\]
We identify $R$ with its represented copy. The Murray--von Neumann
dimension is normalized by $\dim_{R}L^{2}(R,\tau)=1$. The cyclic
vector $\Omega$ is separating for $C$, since $C$ commutes with
$R\vee C$. We impose the conditions 
\begin{equation}
C'\cap N=C,\qquad t<\infty,\qquad X\ \text{is ergodic}.\label{eq:module}
\end{equation}
Thus the label algebra is a MASA in the commutant of the represented
factor. The subspace $\overline{R\Omega}$ is a copy of the standard
module, so $t\ge1$.
\begin{lem}
\label{lem:dimension} Under \eqref{eq:module} the conditional entropy
of the labels satisfies 
\[
\lim_{F\uparrow G}H_{\lambda}(X_{F}\mid R)=\log t,\qquad f(d_{\lambda})=(1-r)\log t.
\]
\end{lem}

\begin{proof}
Let $e$ project onto $\overline{R\Omega}$ and use the trace $\operatorname{Tr}_{N}$
on $N$ with $\operatorname{Tr}_{N}(e)=1$, so that $\operatorname{Tr}_{N}(1)=t$.
For the atoms $q_{i}$ of $C_{F}$, the positive functionals $x\mapsto\langle\Omega,xq_{i}\Omega\rangle$
have densities represented by $eq_{i}e$ under $eNe=R^{\mathrm{op}}$.
If $p_{i}=\operatorname{Tr}_{N}(eq_{i}e)$ and $\rho_{i}$ is the
corresponding normalized state, then, with $\eta(s)=-s\log s$ and
$\eta(0)=0$, 
\begin{align*}
d_{\lambda}(F) & =H(p)-\sum_{i}p_{i}D_{\mathrm{Ar}}(\rho_{i}\Vert\tau)\\
 & =\sum_{i}\operatorname{Tr}_{N}\big(\eta(eq_{i}e)\big)=\operatorname{Tr}_{N}\left(\eta\left(\sum_{i}q_{i}eq_{i}\right)\right).
\end{align*}
The last step uses the polar decomposition of $q_{i}e$ and orthogonality
of the $q_{i}$. The sum inside $\eta$ is the conditional expectation
of $e$ onto $C_{F}'\cap N$. By the reverse martingale theorem and
maximal abelianness, 
\[
\sum_{i}q_{i}eq_{i}=E_{C_{F}'\cap N}(e)\longrightarrow E_{C'\cap N}(e)=E_{C}(e)\quad\text{in }L^{2}(N,\operatorname{Tr}_{N}).
\]
The simultaneous shifts preserve $e$, $C$ and $\operatorname{Tr}_{N}$.
By ergodicity $E_{C}(e)$ is scalar, and taking traces gives $E_{C}(e)=t^{-1}1$.
Polynomial approximation of $\eta$ on $[0,1]$ now gives 
\[
\lim_{F\uparrow G}d_{\lambda}(F)=t\,\eta(1/t)=\log t.
\]
The conditional function is submodular by the chain rule and data
processing. Every set in the expression $F_{n}(d_{\lambda})$ exhausts
$G$, and the coefficients sum to $1-r$. 
\end{proof}
Without ergodicity the same calculation gives $\operatorname{Tr}_{N}(\eta(E_{C}(e)))$
in place of $\log t$. If $R\subset S_{0}$ is a finite-index inclusion
of $\mathrm{II}_{1}$ factors and the left module is $L^{2}(S_{0})$,
the number in the lemma is the Jones index \cite{Jones}, 
\[
t=\dim_{R}L^{2}(S_{0})=[S_{0}:R].
\]
The dimension formula applies whether or not such an inclusion is
given.

\subsection{A variational formula for the Connes--Størmer shift}
\begin{thm}
\label{th:stcs} Let $R=R_{D}$ with its Connes--Størmer shift. For
every stationary coupling with a finite-alphabet classical process
satisfying \eqref{eq:module}, 
\begin{equation}
f(X)+(r-1)\log t\le H_{D}.\label{eq:dimineq}
\end{equation}
Consequently, with the same restriction on both suprema, 
\[
H_{D}=\sup_{\lambda}\big\{ f(X)-f(d_{\lambda})\big\}=\sup_{\lambda}\big\{ f(X)+(r-1)\log\dim_{R_{D}}\mathcal{H}_{\lambda}\big\}.
\]
\end{thm}

\begin{proof}
We use the lifting argument of Neshveyev and Størmer \cite[p. 422, proof of Proposition 1]{NSI}.
This step requires no index bound. Write $M=\mathcal{M}_{D}$ and
let $P_{D}:M\to R$ be the product-state-preserving expectation. For
a continuous function $b$ of the labels put 
\[
\widetilde{\lambda}(x\otimes b)=\lambda(P_{D}(x)\otimes b).
\]
This state is stationary by equivariance. Restriction to $R$ recovers
$\lambda$, so data processing for $P_{D}$ and for the inclusion
gives 
\begin{equation}
H_{\widetilde{\lambda}}(X_{F}\mid M)=H_{\lambda}(X_{F}\mid R)\qquad(F\subset G\text{ finite}).\label{eq:liftlabels}
\end{equation}

We verify that $C$ remains maximal abelian in the commutant of the
enlarged left action. Split off the standard submodule $e\mathcal{H}_{\lambda}$
from Lemma~\ref{lem:dimension}. By comparison of finite modules,
for some integer $k\ge t$ we may write 
\[
\mathcal{H}_{\lambda}=p\big(L^{2}(R,\tau_{D})\otimes\mathbb{C}^{k}\big),\qquad1\otimes e_{11}\le p\in R^{\mathrm{op}}\otimes M_{k}(\mathbb{C}),\qquad\Omega=\widehat{1}\otimes\delta_{1},
\]
where $\delta_{1}$ is the first coordinate vector. Here $e=1\otimes e_{11}$
and $\widehat{1}$ denotes the trace vector. Use the standard right
action of $M^{\mathrm{op}}$ to form 
\[
\widetilde{\mathcal{H}}=p\big(L^{2}(M,\psi_{D})\otimes\mathbb{C}^{k}\big),\qquad\widetilde{N}=p\big(M^{\mathrm{op}}\otimes M_{k}(\mathbb{C})\big)p.
\]
The commutant of the left copy of $M$ is $\widetilde{N}$. The original
$N=p(R^{\mathrm{op}}\otimes M_{k}(\mathbb{C}))p$ is a subalgebra
of $\widetilde{N}$. For $a\in R$, the standard right action on the
larger space restricts to right multiplication on $L^{2}(R,\tau_{D})$
since $a$ is in the centralizer. For the left action we have 
\[
\langle a\xi_{\psi_{D}},xb\xi_{\psi_{D}}\rangle=\tau_{D}\big(a^{*}P_{D}(x)b\big)\qquad(a,b\in R,\ x\in M).
\]
Thus the compression to $\mathcal{H}_{\lambda}$ of left multiplication
by $x$ is $P_{D}(x)$, and $\Omega$ realizes $\widetilde{\lambda}$.

Let $\operatorname{Tr}_{k}$ be the ordinary matrix trace. The projection
$p$ is fixed by the modular group of $\psi_{D}^{\mathrm{op}}\otimes\operatorname{Tr}_{k}$.
The normalized restriction $\widetilde{\psi}$ to $\widetilde{N}$
is therefore almost periodic and has centralizer 
\[
(\widetilde{N})^{\widetilde{\psi}}=p(R^{\mathrm{op}}\otimes M_{k}(\mathbb{C}))p=N.
\]
Applying the observation at the beginning of Section~\ref{subsec:fab}
to $C\subset N$ gives 
\[
(M\vee C)'=C'\cap\widetilde{N}=C.
\]
In particular the projection onto $\overline{(M\vee C)\Omega}$ belongs
to $C$ and fixes $\Omega$, so it is the identity.

Apply Theorem~\ref{th:cond} to the left sites of $M$ with both
conditioning algebras equal to $C$. Thus $h_{C}(F)=H_{\widetilde{\lambda}}(M_{D}(F)\mid C)$
satisfies $f(h_{C})\ge0$. Apply Proposition~\ref{prop:exchange}
to the joint block entropy of the left sites and the classical labels.
For fixed $F$, continuity from below of relative entropy on the increasing
algebras $M_{D}(U)\otimes C_{F}$ gives
\[
\lim_{U\uparrow G}H_{\widetilde{\lambda}}(X_{F}\mid M_{D}(U))=H_{\widetilde{\lambda}}(X_{F}\mid M).
\]
The limit with the left block fixed is $h_{C}(U)$ by Lemma~\ref{lem:cond-chain}.
Using \eqref{eq:liftlabels} and Lemma~\ref{lem:dimension} gives
\[
f(X)+f(h_{C})=H_{D}+f(d_{\lambda})=H_{D}+(1-r)\log t.
\]
This proves \eqref{eq:dimineq}. The product diagonal in the standard
right action has $t=1$ and $f(X)=H_{D}$, proving the variational
formula. 
\end{proof}

\subsection{Sharpness}

For an ergodic $m$-to-one extension $X\to Y$ with finite generators
and uniform conditional measures on the fibres, Bowen’s formula \cite[Corollary 1.4]{BowenAR}
gives
\[
f(Y)=f(X)+(r-1)\log m.
\]
In the example below the fibre cardinality is exactly the module dimension
in Theorem~\ref{th:stcs}.

Equality can hold for every positive integer $t=m$. Choose a surjection
$\pi:G\to\mathbb{Z}/m\mathbb{Z}$. To the product diagonal process
$Y$ adjoin an independent uniform variable $j\in\mathbb{Z}/m\mathbb{Z}$,
using the labels 
\[
X_{g}=(Y_{g},j+\pi(g)).
\]
The kernel of $\pi$ acts ergodically on the Bernoulli process, and
the quotient acts transitively on the second coordinate. The joint
process is therefore ergodic. If $A\subset R_{D}$ is the product
diagonal, the coupling is represented by 
\[
\mathcal{H}_{\lambda}=L^{2}(R_{D})\otimes\mathbb{C}^{m},\qquad C=A^{\mathrm{op}}\otimes\ell^{\infty}(\mathbb{Z}/m\mathbb{Z}),\qquad\Omega=\widehat{1}\otimes m^{-1/2}(1,\ldots,1).
\]
This label algebra is maximal abelian in $R_{D}^{\mathrm{op}}\otimes M_{m}(\mathbb{C})$.
Every nonempty set of labels determines $j$, so 
\[
H(X_{F})=|F|H_{D}+\log m\quad(F\ne\varnothing),\qquad f(X)=H_{D}-(r-1)\log m.
\]
If instead the extra label is constant along each orbit with a nonuniform
law $p$ of full support, the same module and MASA occur with vector
$\widehat{1}\otimes(\sqrt{p_{i}})_{i}$. The conditional entropy of
any nonempty block given $R_{D}$ is now $H(p)$. Thus for $r>1$,
\[
f(X)+(r-1)\log t=H_{D}+(r-1)\big(\log m-H(p)\big)>H_{D}.
\]
This shows where the ergodicity assumption in Theorem~\ref{th:stcs}
is needed.

\section{The domain of $I_{\phi}$}\label{app:domain}

The difference in Theorem~\ref{th:inv} may be undefined for one
generating channel and well-defined for another. We first illustrate
this for the trivial action on $\mathbb{C}$. In the second example
the action admits generating channels, but the difference is undefined
for every such channel.

\emph{The scalar action.} Let $G=\mathbb{F}_{r}$, $2\leq r<\infty$,
and let $\pi:G\to\mathbb{Z}$ send one free generator to $1$ and
the others to $0$. Let $C$ be the abelian algebra of the fair binary
Bernoulli shift of $\mathbb{Z}$, with product measure $\mu$ and
the action $\beta$ of $G$ obtained through $\pi$. Denote the join
of the translates of the coordinate partition over a finite set $F\subset G$
by $Z_{F}$. Then
\[
a(F)=H(Z_{F})=|\pi(F)|\log2,\qquad a(B_{n})=(2n+1)\log2.
\]
Thus $f(a)=-\infty$ by Lemma~\ref{lem:strict}. For the trivial
action on $\mathbb{C}$, the law of this process defines a generating
channel with $h=c=a$, since the pairing is a product state. For the
same action, the identity channel on $\mathbb{C}$ gives $h=c=0$.

\emph{The product action.} Take a nonscalar $D$ and form the product
action
\[
(M,\phi,\alpha)=(C,\mu,\beta)\,\overline{\otimes}\,(R_{D},\tau_{D},\sigma^{D}).
\]
Write $\Psi$ for the channel of Lemma~\ref{lem:block}. We have
$f(h_{\Psi})=H_{D}$ and $f(c_{\Psi})=-\infty$ by the proof of Corollary~\ref{cor:centralizer}.
The product of the coordinate channel of $C$ and $\Psi$ is a generating
channel for $M$. Indeed, the product expectations onto the algebras
generated by $Z_{F}$ and $R_{D}(F)$ converge pointwise ultraweakly
to the identity. Each such expectation factors through the corresponding
finite product channel, using the partition construction of Theorem~\ref{th:probability}
on the first factor and the inclusion $R_{D}(F)\subset M_{D}(F)$
on the second.

Let $\Phi$ be any generating channel for $M$. Pair $\Phi_{U}$ on
the left with the product of $\Psi_{V}$ and the coordinate channel
of $Z_{F}$ on the right, as in \eqref{eq:pair}. Write $X_{U}$ and
$Y_{V}$ for the observations given by $\Phi_{U}$ and $\Psi_{V}$
in this joint state. Thus $H(X_{U},Y_{V},Z_{F})$ is the entropy on
the three finite-dimensional channel domains. For fixed $F$ we have
\[
\lim_{U\uparrow G}H(Z_{F}\mid X_{U})=0.
\]
Indeed, conditioning further on a copy of the classical label $Z_{F}$
gives zero, so strong subadditivity gives the lower bound. For the
upper bound, the same partition on the left gives zero since its projections
are central. The approximation argument of Lemma~\ref{lem:cond}
therefore gives the limit. Putting $h_{0}(U)=\lim_{F\uparrow G}H(X_{U}\mid Z_{F})$,
we obtain from Proposition~\ref{prop:exchange} applied to $H(X_{U},Z_{F})$
\[
f(h_{\Phi})=f(a)+f(h_{0})=-\infty.
\]

Apply the same proposition to
\[
L(U,V)=\lim_{F\uparrow G}H(X_{U},Y_{V}\mid Z_{F}).
\]
The limit exists by strong subadditivity and the lower bound for conditional
entropy. Submodularity passes to the limit, and invariance follows
by translating all three sets simultaneously. The marginals are $h_{0}$
and $h_{\Psi}$, since $Y_{V}$ and $Z_{F}$ are independent. For
example, the chain rule gives
\[
L(U,V)-h_{\Psi}(V)=\inf_{F}H(X_{U}\mid Y_{V},Z_{F}).
\]
Taking the infimum over the conditioning sets in each order, we claim
that
\[
\begin{aligned}\inf_{V,F}H(X_{U}\mid Y_{V},Z_{F}) & =c_{\Phi}(U),\\
\inf_{U,F}H(Y_{V}\mid X_{U},Z_{F}) & =c_{\Psi}(V).
\end{aligned}
\]
The first equality follows from Lemma~\ref{lem:cond} since the product
channel is generating and the pairs with $V=F$ are cofinal.

For the second equality, strong subadditivity and the fact that $Z_{F}$
is classical give
\[
\begin{aligned}0 & \le H(Y_{V}\mid X_{U})-H(Y_{V}\mid X_{U},Z_{F})\\
 & =H(Z_{F}\mid X_{U})-H(Z_{F}\mid X_{U},Y_{V})\\
 & \le H(Z_{F}\mid X_{U}).
\end{aligned}
\]
For each fixed $F$ the last term tends to zero as $U\uparrow G$.
Since both conditional entropies in the first line decrease with $U$,
their infima over $U$ agree. Thus
\[
\inf_{U,F}H(Y_{V}\mid X_{U},Z_{F})=\inf_{U}H(Y_{V}\mid X_{U}).
\]
Keeping $Y_{V}$ fixed, we may by Lemma~\ref{lem:cond} replace $\Phi$
on the left by the product generating channel. Denoting its observations
by $Y'_{W},Z'_{W}$, we obtain
\[
\begin{aligned}\inf_{U}H(Y_{V}\mid X_{U}) & =\inf_{W}H(Y_{V}\mid Y'_{W},Z'_{W})\\
 & =\inf_{W}H(Y_{V}\mid Y'_{W})=c_{\Psi}(V).
\end{aligned}
\]
Indeed, the joint state is the product of the pairing of $Y_{V}$
and $Y'_{W}$ on $R_{D}$ with the law of $Z'_{W}$, and the last
equality follows from Lemma~\ref{lem:cond} applied to $\Psi$ on
$R_{D}$.

Proposition~\ref{prop:exchange} now gives
\[
f(h_{0})+f(c_{\Psi})=f(h_{\Psi})+f(c_{\Phi}).
\]
Since $f(h_{\Psi})$ is finite and $f(c_{\Psi})=-\infty$, we have
$f(c_{\Phi})=-\infty$. Thus $f(h_{\Phi})=f(c_{\Phi})=-\infty$ for
every generating channel $\Phi$ of this action.

\end{document}